\documentclass[12pt]{amsart}
\usepackage{latexsym}
\usepackage{enumitem}
\usepackage{graphicx}
\usepackage{ragged2e}
\usepackage{subfig}
\usepackage{float}
\usepackage{relsize}
\usepackage{textcomp}
\usepackage[top=3.2cm,bottom=3.8cm,left=3cm,right=2cm]{geometry}
\usepackage{mathrsfs}
\usepackage{amssymb}
\usepackage{amsbsy}
\usepackage{amsmath}
\usepackage{tikz}
\usepackage{bm}
\usepackage{xcolor}
\usepackage[colorlinks,linkcolor=blue,citecolor=blue,pagebackref]{hyperref}
\renewcommand {\thefootnote}{\fnsymbol{footnote}}

\def \dfrac {\displaystyle \frac}

\newtheorem{thm}{Theorem}[section]
\newtheorem{lem}[thm]{Lemma}

\newtheorem{rem}[thm]{Remark}

\newtheorem{conjecture}{Conjecture}
\theoremstyle{definition}

\def\rn{\mathbb{R}^n}
\def\s{\mathbb{S}^{n-1}}
\def\V{\mathcal{V}}
\newcommand{\dd}{\,\mathrm d}

\DeclareMathOperator{\conv}{conv}
\DeclareMathOperator{\pos}{pos}
\DeclareMathOperator{\intt}{int}
\DeclareMathOperator{\relint}{relint}

\DeclareMathOperator{\lin}{lin}

\DeclareMathOperator{\ext}{ext}
\DeclareMathOperator{\vertices}{vert}
\DeclareMathOperator{\arctanh}{arctanh}
\DeclareMathOperator{\Vol}{Vol}

\allowdisplaybreaks[4]

\numberwithin{equation}{section}

\newcommand\nnfootnote[1]{%
  \begin{NoHyper}
    \renewcommand\thefootnote{}\footnote{#1}%
    \addtocounter{footnote}{-1}%
  \end{NoHyper}
}

\makeatletter
\SetLabelAlign{hang}{%
  #1%
  \aftergroup\adjustparshapeindent}
\newcommand*\adjustparshapeindent{%
  \@ifnextchar\egroup
    {\aftergroup\adjustparshapeindent}
    {\adjustparshapeindent@auxi}}
\newcommand*\adjustparshapeindent@auxi{%
  \unless\ifdim\wd\@tempboxa=\labelwidth
    \adjustparshapeindent@auxii
  \fi}
\newcommand*\adjustparshapeindent@auxii{%
  \dimen@ = \dimexpr\wd\@tempboxa-\labelwidth\relax
  \labelwidth = \wd\@tempboxa
  \advance\linewidth -\dimen@
  \advancemargin \dimen@
  \advance\@totalleftmargin \dimen@
  \parshape \@ne \@totalleftmargin \linewidth}
\makeatother

\begin{document}
\begin{center}
  {\large \bf On the symmetric Mahler conjecture in Funk geometry}
\end{center}

\vskip 10pt

\begin{center}
  {\bf Matthieu\enspace Fradelizi\textsuperscript{1}\quad\quad Cheng\enspace Lin\textsuperscript{1,\thinspace2}}\\~~ \\
  \small{ \textsuperscript{1} Univ Gustave Eiffel, Univ Paris Est Creteil, CNRS, LAMA UMR8050 F-77447 Marne-la-Vallée, France}
\\
  \small{\textsuperscript{2} School of Mathematical Sciences, Key Laboratory of Intelligent Computing and Applications (Ministry of Education), Tongji University, Shanghai, 200092, China}
\end{center}

\vskip 5pt
\nnfootnote{E-mail addresses: 1. matthieu.fradelizi@univ-eiffel.fr; 2. lcbruce@foxmail.com.}

\begin{center}
  \begin{minipage}{15cm}
  {\bf Abstract:}
  We prove that Hanner polytopes are precisely the minimizers of the Holmes–Thompson volume of Funk balls of any fixed positive radius centered at the origin, among all origin-symmetric convex bodies in $\rn$. This settles the symmetric case of a conjecture of Faifman, Vernicos and Walsh, which interpolates between the symmetric Mahler conjecture and Kalai’s flag conjecture. The inequality was recently announced by Kitamura without a characterization of the equality cases. Our approach establishes the inequality and characterizes all equality cases.

  \end{minipage}
\end{center}

\vskip 20pt
\section{\bf Introduction}
\label{1}
\vskip 10pt

The setting of this article is the $n$-dimensional Euclidean space $\rn$
with the standard inner product $\langle\cdot,\cdot\rangle$.
A \emph{convex body} in $\rn$ is a compact convex set with nonempty
interior. For a convex body $K$ containing the origin in its interior,
its \emph{polar body} is defined by
\[
    K^\circ=\{y\in\rn:\langle x,y\rangle\leq1,\ \forall x\in K\}.
\]
Throughout this article, we use $|A|_k$ to denote the $k$-dimensional
Hausdorff measure of $A$ and often omit the subscript $k$ when it is
equal to the dimension of the affine hull of $A$.

Mahler's conjectures on the minimum volume product of convex bodies
have long been among the most celebrated problems in convex geometry. The \emph{volume product} of a convex body $K\subset\rn$ is defined by
\[
    \mathcal P(K)=\min_{z\in\intt K}|K|\,|(K-z)^\circ|.
\]
It is well known that the minimum is attained at a unique point
$s(K)\in\intt K$, called the Santal\'o point of $K$.
Note that $\mathcal P(K)$ is invariant under invertible affine
transformations. If $K$ is origin-symmetric, then $s(K)=0$ and
hence $\mathcal P(K)=|K||K^\circ|$.

While the sharp upper bound for the volume product is given by
the Blaschke-Santal\'o inequality, the problem on
its sharp lower bound dates back to the work of Mahler
\cite{Mahler,Mahler2} in the 1930s.
In their modern formulation (see, e.g., \cite[Conjectures 1 and 2]{FMZ}), Mahler's
conjectures assert that
\[
    \mathcal P(K)\geq\frac{(n+1)^{n+1}}{(n!)^2}
\]
for every convex body $K\subset\rn$, with equality if and
only if $K$ is a simplex, and that
\begin{align*}
    \mathcal P(K)=|K||K^\circ|\geq\frac{4^n}{n!}
\end{align*}
for every origin-symmetric convex body $K\subset\rn$,
with equality if and only if $K$ is a Hanner polytope.

 Mahler's conjectures have attracted considerable attention over
the past several decades. Both conjectures are trivial for $n=1$.
In dimension two, Mahler \cite{Mahler,Mahler2} proved both
inequalities; the equality cases were subsequently characterized
by Reisner \cite{Reisner86} in the symmetric case and by
Meyer \cite{Meyer91} in the general case.
In dimension three, the symmetric conjecture, including its equality
cases, was settled by Iriyeh and Shibata \cite{IS}. Subsequently,
a shorter proof, together with a stability result, was 
given by Fradelizi, Hubard, Meyer, Rold\'an-Pensado and
Zvavitch \cite{FHMRZ}.
More recently, Chen, Li, Xi and Xu \cite{CLXX} established the
three-dimensional Mahler conjecture for general convex bodies,
including its equality cases, and gave a new proof of the symmetric
case.
In October 2026, OpenAI \cite{OAI,OAI2} announced proofs of both
the general and symmetric Mahler conjectures in all dimensions,
including the characterization of their equality cases.
We refer to the survey \cite{FMZ}
for further results and for
connections with other areas of mathematics.

In their study of the volume growth in Funk geometry, Faifman, Vernicos
and Walsh \cite{FVW} proposed a strengthening of Mahler's conjecture
concerning the minimization of the Holmes-Thompson volume of Funk balls
(see also \cite{Faifman} for the related maximization problem).
For a convex body $K$ containing the origin in its interior, consider the functional
\[
    \V_\tau(K)=\int_{\tau K}|(K-x)^\circ|\dd x,\quad 0<\tau<1.
\]
For $R>0$, the Funk ball of radius $R$ centered at the origin
in the Funk geometry of $K$ is given by $B_K(R)=(1-e^{-R})K$, and its
Holmes-Thompson volume is (see \cite[Section~2.1]{FVW})
\[
    \Vol_K(B_K(R))=\frac{\V_{1-e^{-R}}(K)}{|B_2^n|}.
\]
 Faifman, Vernicos and Walsh \cite[Conjecture~1.1]{FVW} conjectured
that, for every fixed positive radius, this volume is minimized
by simplices with barycenter at the origin and, in the
origin-symmetric case, by Hanner polytopes.
The symmetric case of their conjecture can be formulated as follows.

\begin{conjecture}[Faifman-Vernicos-Walsh]
\label{conjecture}
Let $K\subset\rn$ be an origin-symmetric convex body and let
$0<\tau<1$. Then
\[
    \V_\tau(K)\geq\frac{(4\arctanh\tau)^n}{n!},
\]
with equality if and only if $K$ is a Hanner polytope.
\end{conjecture}

One important feature of this conjecture is its connection with
two celebrated problems in convex geometry. By \cite[Lemma~2.1]{FVW} and a change of variables,
the functional $\V_\tau(K)$ admits the integral representation
\begin{align*}
    \V_\tau(K)=\tau^n\int_K\int_{K^\circ}
    \frac{\dd y\dd x}{(1-\tau\langle x,y\rangle)^{n+1}}.
\end{align*}
In particular, $\V_\tau$ is invariant under invertible linear
transformations, and  the conjectured inequality recovers the symmetric Mahler inequality by letting
$\tau\to0^+$. On the other hand, Faifman, Vernicos and
Walsh \cite[Theorem~1.2]{FVW} showed that for a polytope $P\subset\rn$
containing the origin in its interior,
\[
    \lim_{R\to\infty}\frac{\V_{1-e^{-R}}(P)}{R^n}
    =\frac{|\operatorname{Flags}(P)|}{(n!)^2},
\]
where $\operatorname{Flags}(P)$ is the set of complete flags of $P$
and $|\operatorname{Flags}(P)|$ is its cardinality. Thus,
as $R\to\infty$, the conjectured inequality yields
\[
    |\operatorname{Flags}(P)|\geq2^n n!
\]
for every origin-symmetric $n$-dimensional polytope $P$, which is the
lower bound in Kalai's flag conjecture (see, e.g., \cite{FVW,Kalai}). Therefore,
Conjecture \ref{conjecture} interpolates
between the symmetric Mahler conjecture and  Kalai's flag conjecture.
Recently, Winter \cite{Winter} showed that the symmetric Mahler
inequality directly implies the latter lower bound.

In \cite[Theorem~1.3]{FVW}, Faifman, Vernicos and Walsh
established their conjecture for unconditional convex
bodies, including the equality cases. More recently,
Kitamura \cite{Kitamura} announced a proof of the inequality
for general origin-symmetric convex bodies, without
characterizing the equality cases.
In this article, we prove the inequality and characterize
all equality cases, thereby settling
Conjecture~\ref{conjecture}.

\begin{thm}
\label{1.1}
Let $K\subset\rn$ be an origin-symmetric convex body and let $0\leq\tau<1$.
Then
\[
    \int_K\int_{K^\circ}
    \frac{\dd x\dd y}{(1-\tau\langle x,y\rangle)^{n+1}}
    \geq\frac{1}{n!}
    \left(\frac{4\arctanh\tau}{\tau}\right)^n,
\]
with equality if and only if $K$ is a Hanner polytope.
\end{thm}

In particular, Theorem~\ref{1.1} recovers the symmetric Mahler
inequality by taking $\tau=0$. Our proof builds on the geometric
and analytic arguments developped in \cite{Kitamura, OAI2}, but is organized
in a way that separates the geometric characterization of the
equality cases from the choice of the auxiliary functions.
It consists of three main ingredients.

First, motivated by the geometric construction for polytopes
in \cite[Section~6]{OAI2}, we introduce, for an arbitrary
origin-symmetric convex body $K$ and a concave function $\lambda$
on $[-1,1]$, a family of convex sets $L_\lambda^K(y)$ and the
corresponding sets $U_\lambda^K(x,y)$. Taking the union over
$x\in L_\lambda^K(y)$ of the convex hulls of
$\{0\}\cup U_\lambda^K(x,y)$, we obtain a subset
$S_\lambda^K(y)$ of $K$ for each $y\in K^\circ$.
Formulating the geometric construction directly for arbitrary
convex bodies allows us to characterize the equality cases
without tracing equality through the approximation by polytopes. Under suitable assumptions on $\lambda$, we show that the condition
\[
    S_\lambda^K(y)=K,\quad \forall\,y\in K^\circ,
\]
characterizes Hanner polytopes (see Theorem~\ref{thm:coverage}).

Second, extending the arguments in \cite{Kitamura,OAI2}, we
establish a weighted integral inequality for a general strictly
concave function $\lambda$, rather than for a particular choice
of $\lambda$. More precisely, we consider a conformal map $\Phi$
from the unit disk $\mathbb D$ onto 
the planar domain
\[
    D_\lambda=\{s+it:-1<t<1,\ -\lambda(-t)<s<\lambda(t)\}.
\]
If its boundary parametrization $\theta$ satisfies
$\Phi(e^{i\theta(t)})=\lambda(t)+it$ and
$0<2c(1-\tau t)\theta'(t)\leq\pi$, we prove that (see Theorem~\ref{general-lambda-integral})
\[
    \int_{K^\circ}\int_{S_\lambda^K(y)}
    \frac{\dd x\dd y}{(1-\tau\langle x,y\rangle)^{n+1}}
    \geq\frac{(4c)^n}{n!}.
\]

Finally, we determine the largest admissible constant $c$
and construct a conformal map with the corresponding boundary
parametrization. This provides a natural explanation for
the particular choices of auxiliary functions in
\cite{Kitamura,OAI2}. Since $S_\lambda^K(y)\subset K$,
the desired inequality follows. Equality implies that
$S_\lambda^K(y)$ has full volume in $K$ for almost every
$y\in K^\circ$, and the geometric characterization established
in Section~\ref{3} shows that $K$ must be a Hanner polytope.

The article is organized as follows. In Section~\ref{2}, we collect
the necessary preliminaries from convex geometry, differential forms
and conformal mapping theory. Section~\ref{3} is devoted to the
geometric characterization of Hanner polytopes. In Section~\ref{4},
we establish the weighted integral bound for a general strictly
concave function $\lambda$. In Section~\ref{5}, we construct the
required conformal map and complete the proof of Theorem~\ref{1.1}.
The auxiliary results on Hanner polytopes are proved in
Appendix~\ref{app:hanner}.

\vskip 3pt
\textbf{Acknowledgments.} This project was initiated during a visit by the second-named author to the LAMA at University Gustave Eiffel, and he is grateful to the LAMA for its hospitality.  The second-named author is supported by the Program of China Scholarship Council (Grant No. 202606260089).

\textbf{AI disclosure statement}. The initial proof was produced by an LLM in response to prompts from the second-named author. Both authors verified and revised the argument, and rewrote it to make it more accessible. The LLM was then used to polish the writing.

\vskip 20pt
\section{\bf Preliminaries}
\label{2}
\vskip 5pt

\subsection{Convex geometry and Hanner ploytopes}
\label{2.1}
\
\vskip 5pt
    Write $[x, y]= \{(1-t)x + t y :0\leq t\leq 1 \}$ for $x,y\in\rn$. We denote by $\s$ the boundary of the  unit ball $B_2^n$ in $\rn$.  The $k$-dimensional Hausdorff measure is denoted by $\mathcal{H}^k$.  For a set $A\subset \rn$, $\lin A$  denotes its
linear hull, while $\overline{A}$, $\intt A$, $\partial A$ denotes its closure, interior and boundary, respectively. The interior of $A$ relative to its affine hull is denoted by $\operatorname{relint} A$, and $\conv A$ $(\pos A)$ denotes the set of all convex combinations (positive combinations) of any finitely
many elements of $A$.

Let $A\subset\rn$ be a nonempty compact convex set.
A \emph{face} of $A$ is a convex subset $F \subset A$ such that 
$[x, y]\subset A$ with $F \cap \relint [x, y]\neq \emptyset$ is contained in $F$.
The empty set $\emptyset$ and $A$ itself are faces of $A$; the other faces are
called \emph{proper}. A proper face of dimension $\dim A-1$
is called a \emph{facet}. A point $x\in A$ is called an
\emph{extreme point} of $A$ if $\{x\}$ is a face of $A$.
We write $\ext A$ for the set of extreme points of $A$.
If $A$ is a polytope, its extreme points are called
\emph{vertices}, and we write $\vertices A=\ext A$.

The \emph{support function} of $A$ is defined by
$h_A(x) = \sup \{\langle x,y\rangle: y\in A\},\; x\in\rn$. For $x\in\rn\backslash\{0\}$, the \emph{support set} of $A$ at $x$ is defined as $F(A,x)=\{y\in A: h_A(x)=\langle x,y\rangle \}$. Every support set of $A$ is a face of $A$, and every proper
face of a polytope is a support set
(see, e.g., \cite[Corollary~2.4.2]{Schneider}).

 For a nonempty closed convex set $A\subset\rn$
and $x\in A$, its \emph{normal cone} is $N_A(x)=\{\nu\in\rn:\langle\nu,y-x\rangle\leq0, \ \forall y\in A\}.$
For a convex function $f$ on a convex domain, its
\emph{subdifferential} at $x$ is $\partial f(x)=\{v:f(y)\geq f(x)+\langle v,y-x\rangle \text{ for every }y\text{ in the domain}\}.$

Let $E$ and $F$ be complementary subspaces of $\rn$.
For convex bodies $K\subset E$ and $L\subset F$, their
\emph{$\ell_1$-sum} and \emph{$\ell_\infty$-sum} are defined by
\[
    K\oplus_1 L=\conv(K\cup L)
    \quad\text{and}\quad
    K\oplus_\infty L=K+L=\{x_1+x_2:x_1\in K,\,x_2\in L\},
\]
respectively. The \emph{Hanner polytopes} are defined recursively.
In dimension one, they are precisely the nondegenerate
origin-symmetric segments. For $n\geq 2$, an $n$-dimensional
Hanner polytope is the $\ell_1$-sum or the $\ell_\infty$-sum
of two lower-dimensional Hanner polytopes lying in
complementary subspaces of $\rn$.

\subsection{Complex differential forms and conformal maps}
\label{2.2}
\

We identify $\mathbb R^{2n}$ with $\mathbb C^n$ by
$(x,y)\mapsto x+iy$, and extend the real pairing complex-linearly:
\[
 \langle v,x+iy\rangle=\langle v,x\rangle+i\langle v,y\rangle,
 \quad v\in\rn.
\]
Let $d=d'+d''$ be the decomposition of the exterior derivative
into its $(1,0)$ and $(0,1)$ parts. On smooth functions,
\[
 d'f=\sum_j f_{z_j}\,dz_j\quad \text{and}\quad
 d''f=\sum_j f_{\bar z_j}\,d\bar z_j,
\]
where $f_{z_j}=(f_{x_j}-if_{y_j})/2$,
$f_{\bar z_j}=(f_{x_j}+if_{y_j})/2$, 
$dz_j=dx_j+i\,dy_j$ and $
d\bar z_j=dx_j-i\,dy_j$. We use the normalization
\[
 d^c=\frac{i}{2\pi}(d''-d')
\]
as in \cite[Chapter~III, Section~3]{Demailly}. Thus, $d^cf=\frac{1}{2\pi}\sum_{j}(f_{x_j}dy_j-f_{y_j}dx_j)$ and $dd^c=\frac{i}{\pi}d'd''$.
The notation $(dd^cf)^q$ denotes the
$q$-fold exterior product of $dd^cf$. In particular,
\begin{equation*}
 (dd^cf)^n=n!\left(\frac2\pi\right)^n
                \det(f_{z_j\bar z_\ell})\,dV,
\end{equation*}
where $dV=dx_1\wedge dy_1\wedge\cdots\wedge dx_n\wedge dy_n$
is Lebesgue measure with the complex orientation.

Write $\mathbb{D}=\{\zeta\in\mathbb{C}:|\zeta|<1\}$. For an open set $\Omega\subset\mathbb{C}$, a function $f:\Omega\to\mathbb{C}$ is \emph{holomorphic} 
if it is complex differentiable at every point of $\Omega$, and $f$ is \emph{conformal} if it is  holomorphic and one-to-one. We collect some preliminary results on conformal maps.

\begin{lem}
    \label{conformal}
Let $D\subset\mathbb{C}$ be a bounded convex domain containing $0$. 
\begin{enumerate}[label=\upshape(\arabic*)]
\item There is a conformal bijection $\Phi:\mathbb{D}\to D$ with $\Phi(0)=0$,
and every such map extends to a homeomorphism of the closures.
\item If $D=-D$, then every conformal bijection
$\Phi\colon\mathbb D\to D$ with $\Phi(0)=0$ is odd.
\item For every $z\in\partial D$, there exists a unique conformal
bijection $\Phi\colon\mathbb D\to D$ such that
$\Phi(0)=0$ and $\Phi(i)=z$.
\end{enumerate}
\end{lem}
\begin{proof}
    (1) follows from the Riemann mapping theorem and Carath\'eodory's theorem (see, e.g., \cite[Theorems~2.14 and~2.24]{Beliaev}). Moreover, $(2)$ and $(3)$ hold true since every conformal automorphism of $\mathbb D$ fixing $0$ is a rotation (see, e.g., \cite[Proposition~2.5]{Beliaev}).
\end{proof}
\begin{lem}
    \label{boundary to conformal}
Let $f$ be holomorphic on $\mathbb{D}$ and continuous on $\overline{\mathbb{D}}$. If $f$ is a continuous orientation preserving bijection from $\partial\mathbb{D}$  onto a Jordan curve $\Gamma$, then $f$ is a conformal bijection from $\mathbb{D}$ onto the domain bounded by $\Gamma$.
\end{lem}
\begin{lem}[Schwarz formula]
\label{Schwarz formula}
    If $f$ is holomorphic on $\mathbb{D}$ and continuous on $\overline{\mathbb{D}}$, then 
    \begin{align*}
        f(z)=\frac{1}{2\pi}\int_{0}^{2\pi}\frac{e^{i\theta}+z}{e^{i\theta}-z}\text{\rm Re}(f(e^{i\theta}))\;d\theta+i\text{\rm Im}(f(0)),\quad z\in\mathbb{D}.
    \end{align*}
\end{lem}
We refer to \cite[Theorem 2.28 and Proposition 2.39]{Beliaev} for the proofs of Lemma \ref{boundary to conformal} and Lemma \ref{Schwarz formula}, respectively.

\section{\bf A characterization of Hanner polytopes}
\label{3}
\vskip 10pt
Throughout this section, let $K$ be an origin-symmetric convex body in $\rn$, and let \(\lambda\in C([-1,1])\) be concave.
For $x\in \rn$ and $y\in K^\circ$,  let
\begin{equation*}
\begin{aligned}
 L_\lambda^K(y)&=\{x:\langle v, x\rangle\leq\lambda(\langle v, y\rangle), \forall v\in K\},\\
 U^K_\lambda(x,y)&=\{v\in K:\langle v, x\rangle=\lambda(\langle v, y\rangle)\},\\
 S_\lambda^K(y)&=\bigcup_{x\in L^K_\lambda(y)}
                 \conv\bigl(\{0\}\cup U^K_\lambda(x,y)\bigr).
\end{aligned}
\end{equation*}
Figure~\ref{fig:contact-sets} illustrates these sets
for a regular hexagon in $\mathbb R^2$ and $\lambda(t)=1-|t|,\; t\in[-1,1]$.
 \begin{figure}[H]
\centering
\resizebox{0.9\textwidth}{!}{%
\begin{tikzpicture}[
    x=1.8cm,y=1.8cm,
    >=latex,
    font=\small,
    axis/.style={->,gray,thin},
    body/.style={black,thick},
    region/.style={draw=blue!55!black,
                   fill=blue!15,thick},
    constraint/.style={blue!45!gray,
                       dashed,thin},
    contact/.style={red!75!black}
]

\pgfmathsetmacro{\hh}{sqrt(3)/2}
\pgfmathsetmacro{\rr}{1/(2*sqrt(3))}
\pgfmathsetmacro{\ph}{2/sqrt(3)}
\pgfmathsetmacro{\qh}{1/sqrt(3)}

\def\hexagon{
    (1,0)--(0.5,\hh)--(-0.5,\hh)--
    (-1,0)--(-0.5,-\hh)--(0.5,-\hh)--cycle
}

\def\hexpolar{
    (0,\ph)--(1,\qh)--(1,-\qh)--
    (0,-\ph)--(-1,-\qh)--(-1,\qh)--cycle
}

\begin{scope}

    \draw[gray,thick,dashed] \hexpolar;

    \foreach \sx in {-1,1}{
        \foreach \sy in {-1,1}{
            \draw[constraint]
            (-1.15,{(0.5+1.15*\sx)/(\sy*sqrt(3))})
            --
            (1.15,{(0.5-1.15*\sx)/(\sy*sqrt(3))});
        }
    }

    \path[region]
        (0.5,0)--(0,\rr)--(-0.5,0)--
        (0,-\rr)--cycle;

    \draw[axis] (-1.18,0)--(1.20,0)
        node[right] {$y_1$};
    \draw[axis] (0,-1.25)--(0,1.27)
        node[above] {$y_2$};

    \fill (0,0) circle (1.3pt);
    \node[below left] at (0,0) {$0$};

    \fill[green!45!black] (0,\hh) circle (2pt);
    \node[green!45!black,right]
        at (0,\hh) {$y$};

    \fill[contact] (0.5,0) circle (2pt);
    \node[contact,above right]
        at (0.5,0) {$x$};

    \node[gray!80!black] at (-0.65,0.45)
        {$K^\circ$};
    \node[blue!55!black] at (0.06,0.54)
        {$L_\lambda^K(y)$};

    \node at (0,-1.48)
        {$(a)\enspace L_\lambda^K(y)$};

\end{scope}

\begin{scope}[shift={(3.1,0)}]

    \path[fill=gray!7] \hexagon;

    \path[region]
        (0,0)--(0.5,\hh)--(0.5,-\hh)--cycle;

    \draw[body] \hexagon;

    \draw[axis] (-1.12,0)--(1.13,0)
        node[right] {$x_1$};
    \draw[axis] (0,-1.02)--(0,1.05)
        node[above] {$x_2$};

    \fill (0,0) circle (1.3pt);
    \node[below left] at (0,0) {$0$};

    \fill[contact] (0.5,\hh) circle (2.2pt);
    \fill[contact] (0.5,-\hh) circle (2.2pt);

    \node[contact,above right]
        at (0.5,\hh) {$v_+$};
    \node[contact,below right]
        at (0.5,-\hh) {$v_-$};

    \node at (-0.5,0.45) {$K$};

    \node at (0,-1.48)
        {$(b)\quad U_\lambda^K(x,y)
        =\{v_+,v_-\}$};

\end{scope}

\begin{scope}[shift={(6.2,0)}]

    \path[fill=gray!7] \hexagon;

    \path[region]
        (-0.5,-\hh) rectangle (0.5,\hh);

    \draw[body] \hexagon;

    \draw[constraint]
        (-0.5,\hh)--(0.5,-\hh);
    \draw[constraint]
        (-0.5,-\hh)--(0.5,\hh);

    \draw[axis] (-1.12,0)--(1.13,0)
        node[right] {$x_1$};
    \draw[axis] (0,-1.02)--(0,1.05)
        node[above] {$x_2$};

    \fill (0,0) circle (1.3pt);
    \node[below left] at (0,0) {$0$};

    \foreach \a in {-0.5,0.5}{
        \foreach \b in {-\hh,\hh}{
            \fill[blue!55!black]
                (\a,\b) circle (1.6pt);
        }
    }

    \node at (0.72,0.18) {$K$};
    \node[blue!55!black] at (0.05,0.63)
        {$S_\lambda^K(y)$};

    \node at (0,-1.48)
        {$(c)\quad S_\lambda^K(y)$};

\end{scope}

\end{tikzpicture}%
}
\caption{The sets $L_\lambda^K(y)$,
$U_\lambda^K(x,y)$ and $S_\lambda^K(y)$
for a regular hexagon $K$ with $x=(1/2,0)$ and $y=(0,\sqrt{3}/2)$.}
\label{fig:contact-sets}
\end{figure}
Note that for every $y\in K^\circ$, $L_\lambda^K(y)$ is a
compact convex set. Moreover, for every $x\in L_\lambda^K(y)$,
$U_\lambda^K(x,y)\neq\emptyset$ if and only if
$x\in\partial L_\lambda^K(y)$.
The following lemma collects some basic properties
of these sets that will be used throughout the article.

\begin{lem}
\label{basic lemma equality}
    The following assertions hold true:
    \begin{enumerate}[label=\upshape(\arabic*)]
        \item  $\conv\bigl(\{0\}\cup U^K_\lambda(x,y)\bigr)\subset N_{L^K_\lambda(y)}(x)$ for $x\in L^K_{\lambda}(y)$.
        \item    For $c\in\mathbb{R}$, $y\in K^{\circ}$ and $T\in \text{\rm GL}(n)$,  $S^K_{\lambda+ct}(y)=S^K_{\lambda}(y)$ and $S_\lambda^{TK}(T^{-t}y)=T S_\lambda^K(y)$. 
        
        \item  The set $\{(p,y): p\in S^K_\lambda(y),\; y\in K^\circ\}$ is compact. In particular, if $|S^K_\lambda(y)|_n=|K|_n$ for almost every $y\in\intt K^\circ$, then $S^K_\lambda(y)=K$ for every $y\in K^\circ$.
    \end{enumerate}
\end{lem}
\begin{proof}
    (1). Since $N_{L^K_\lambda(y)}(x)$ is a convex cone, it suffices to prove that $U^K_\lambda(x,y)\subset N_{L^K_\lambda(y)}(x)$. Let $v\in U^K_\lambda(x,y)$. For any $x_1\in L^K_\lambda(y)$, it follows that $ \langle v, x_1-x\rangle\leq \lambda(\langle v,y\rangle)-\langle v, x\rangle=0$ and hence $v\in N_{L^K_\lambda(y)}(x)$. Therefore, $U^K_\lambda(x,y)\subset N_{L^K_\lambda(y)}(x)$.

    (2). Note that $T^{-t}y\in T^{-t}(K^{\circ})= (TK)^{\circ}$. By the definitions of $L^K_{\lambda}(y)$ and $U^K_{\lambda}(x,y)$,
 \begin{align*}
     L_{\lambda+ct}^K(y)&=\{x:\langle v, x-cy\rangle\leq\lambda(\langle v, y\rangle), \forall v\in K\}=L_{\lambda}^K(y)+cy,\\
 U^K_{\lambda+ct}(x,y)&=\{v\in K:\langle v, x-cy\rangle=\lambda(\langle v, y\rangle)\}= U^K_{\lambda}(x-cy,y),
 \\
 L_{\lambda}^{TK}(T^{-t}y)&=\{x:\langle Tv, x\rangle\leq\lambda(\langle Tv, T^{-t}y\rangle),\; \forall v\in K\}=T^{-t}L_{\lambda}^K(y),
 \\
 U^{TK}_\lambda(T^{-t}x,T^{-t}y)&=\{Tv\in TK: \langle Tv,T^{-t}x\rangle=\lambda(\langle Tv,T^{-t}y\rangle)\}=TU^K_\lambda(x,y).
 \end{align*}
 In particular, $S^K_{\lambda+ct}(y)=S^K_{\lambda}(y)$ and $S_\lambda^{TK}(T^{-t}y)=T S_\lambda^K(y)$.

 (3). Note that $L^K_\lambda(y)\subset (\max |\lambda|) K^{\circ}$ for any $y\in K^{\circ}$. By Carath{\'e}odory's theorem (see, e.g., \cite[Theorem 1.1.4]{Schneider}), $p\in S^K_\lambda(y)$  if and only if
there exist $x\in L^K_\lambda(y)$, $v_1,\ldots,v_{n+1}\in K$ and
$a_1,\ldots,a_{n+1}\geq0$ such that
\[
 p=\sum_{j=1}^{n+1}a_jv_j,\quad \sum_{j=1}^{n+1}a_j\leq1\quad\text{and}\quad
 a_j(\langle v_j, x\rangle-\lambda(\langle v_j, y\rangle))=0 \enspace \text{for}\enspace j=1,\ldots,n+1.
\]
 This implies that $\{(p,y): p\in S^K_\lambda(y),\; y\in K^\circ\}$ is compact. In particular, $S^K_\lambda(y)$ is compact. If $|S^K_\lambda(y)|_n=|K|_n$,  the inclusion $S^K_\lambda(y)\subset K$ implies $S^K_\lambda(y)=K$, since every nonempty relatively open subset of a convex body has positive $n$-dimensional  measure. This completes the proof since $\{(p,y): p\in S^K_\lambda(y),\; y\in K^\circ\}$ is compact.
\end{proof}

To characterize Hanner polytopes, we impose the following
additional assumptions on $\lambda$ in the rest of this section:
\begin{align*}
    \lambda>0\text{ on }(-1,1),\quad
    \lambda(-1)=\lambda(1)=0,\quad\text{and}\quad
    \inf_{t\in(-1,1)}
    \frac{\lambda(t)}{\sqrt{1-t^2}}=0.
\end{align*}
Thus, $0\in L_\lambda^K(y)$ for every $y\in K^\circ$,
and $L_\lambda^K(y)$ is a convex body whenever
$y\in\intt K^\circ$.
\begin{lem}
\label{CL}
    Let $y\in \partial K^{\circ}$. Then $L^K_{\lambda}(y)\subset F(K,y)^{\perp}$ and $U^K_\lambda(0,y)=F(K,y)\cup F(K,-y)$. In particular, if $\dim F(K,y)=n-1$, then  $S^K_{\lambda}(y)=\conv(F(K,y)\cup F(K,-y))$.
\end{lem}
\begin{proof}
     Note that $h_K(y)=1$ since $y\in \partial K^{\circ}$. For $x\in L^K_{\lambda}(y)$ and $v\in F(K,y)$, we have
\begin{align*}
    \langle x,v\rangle\leq \lambda(\langle v,y\rangle)=\lambda(h_K(y))=\lambda(1)=0\quad \text{and}\quad \langle x,-v\rangle\leq \lambda(\langle -v,y\rangle)=\lambda(-1)=0,
\end{align*}
which yields that $L_{\lambda}^K(y)\subset F(K,y)^{\perp}$. 
Since $\lambda>0\text{ on }(-1,1)$ and $ \lambda(-1)=\lambda(1)=0$, 
\begin{align*}
    U^K_\lambda(0,y)=\{v\in K:0=\lambda(\langle v, y\rangle)\}=\{v\in K:|\langle v, y\rangle|=1\}=F(K,y)\cup F(K,-y).
\end{align*}
If $\dim F(K,y)=n-1$, then  $L^K_{\lambda}(y)=\{0\}$ and $S^K_{\lambda}(y)=\conv(F(K,y)\cup F(K,-y))$.
\end{proof}

We are now ready to establish the main result of this section.

\begin{thm}\label{thm:coverage}
 For an origin-symmetric convex body $K$, the following are equivalent:
\begin{itemize}
    \item [\rm(1)] $K$ is a Hanner polytope.
\item [\rm(2)]$S^K_\lambda(y)=K$ for every $y\in K^\circ$.
\item [\rm(3)]$|S^K_\lambda(y)|_n=|K|_n$ for almost every $y\in\intt K^\circ$.
\end{itemize}
\end{thm}
\begin{proof}
By Lemma \ref{basic lemma equality} $(3)$, it suffices to prove (1)$\Leftrightarrow$(2).

 $\textbf{Step 1.}$ Proof of $(1)\Rightarrow (2)$.
 
 Assume that $K$ is a Hanner polytope.
 Fix $y\in\intt K^\circ$ and $p\in K\backslash\{0\}$. Let $x\in L_{\lambda}^K(y)$ satisfy $\langle x,p\rangle=\max\{\langle v,p\rangle: v\in L^K_{\lambda}(y)\}$.
 By the definition of $S_\lambda^K(y)$ and Lemma \ref{basic lemma equality} $(3)$, it suffices to prove that $p\in \conv(\{0\}\cup U^K_\lambda(x,y))$.

 We first prove $p\in\pos U^K_\lambda(x,y)$. Let $C=\pos\bigl(U_\lambda^K(x,y)\cap\vertices K\bigr)$,
which is a closed convex cone since it is finitely generated.
If $p\notin C$, there exists $u\in\rn$ such that
\[
 \langle u,v\rangle\leq0
 \quad\text{for all }v\in U_\lambda^K(x,y)\cap\vertices K
 \quad\text{and}\quad
 \langle u,p\rangle>0.
\]
 Since $K$ has finitely many
vertices and $\langle v,x\rangle
 <\lambda(\langle v,y\rangle)$ for all $v\in\vertices K\backslash U^K_{\lambda}(x,y)$, it follows that, for sufficiently small $\varepsilon>0$,
\[
 \langle v,x+\varepsilon u\rangle
 \leq\lambda(\langle v,y\rangle)
 \quad\text{for all }v\in\vertices K.
\]
Hence $x+\varepsilon u\in L_\lambda^K(y)$ since $\lambda$ is concave, whereas $\langle p,x+\varepsilon u\rangle>\langle p,x\rangle,$
contrary to the choice of $x$. Therefore,
$p\in C\subset\pos U_\lambda^K(x,y)$.

Now, since $p\in K\cap \pos U^K_\lambda(x,y)$, to prove $p\in \conv(\{0\}\cup U^K_\lambda(x,y))$, it suffices to show that $U^K_\lambda(x,y)$ is contained by a proper face of $K$. Define $T:\rn\to \mathbb{R}^2$ as
\begin{align*}
    T(v)=(\langle v,x\rangle,\langle v,y\rangle),\quad v\in\rn.
\end{align*}
Fix $v\in U^K_\lambda(x,y)$. Since $y\in\intt K^{\circ}$, $|\langle v,y\rangle|<1$ and hence  $\partial (-\lambda) (\langle v,y\rangle)\neq \emptyset$. Moreover, there exists $a_v\in \mathbb{R}$ such that $\lambda (t)\leq \lambda(\langle v,y\rangle)+a_v(\langle v,y\rangle-t)$ for every $ t\in [-1,1].$
By $v\in U^K_\lambda(x,y)$ and $x\in L^K_{\lambda}(y)$, it follows that
\begin{align*}
    \langle Tv,(1,a_v)\rangle&=\langle v,x\rangle +a_v\langle v,y\rangle
    \geq \sup_{t\in[-1,1]}\{\langle v,x\rangle+\lambda(t)-\lambda(\langle v,y\rangle)+ta_v\}
    \\
    &=\sup_{t\in[-1,1]}\{\lambda(t)+ta_v\}
    \geq \sup_{p\in K}\{\lambda(\langle p,y\rangle)+a_v\langle p,y\rangle \}
    \\
    &\geq \sup_{p\in K}\{\langle p,x\rangle+a_v\langle p,y\rangle \}=h_{TK}(1,a_v),
\end{align*}
which yields that $Tv\in F(TK,(1,a_v))$ and $h_{TK}(1,a_v)=\sup_{t\in[-1,1]}\{\lambda(t)+ta_v\}$. Since $TK$ is a polytope, the number of faces of $TK$ is finite, and hence there exist real numbers $a_1<\cdots<a_m$ such that $h_{TK}(1,a_j)=\sup_{t\in[-1,1]}\{\lambda(t)+ta_j\}$,
\begin{align*}
    TU^K_\lambda(x,y)\subset \bigcup_{j=1}^m F(TK,(1,a_j))\quad\text{and}\quad TU^K_\lambda(x,y)\cap F(TK,(1,a_j))\neq \emptyset,\enspace j=1,\ldots m.
\end{align*}

 On the other hand, one has $\cup_{j=1}^m F(TK,(1,a_j))\subset (0,\infty)\times\mathbb{R}$. Indeed, for $(r,s)\in F(TK,(1,a_j))$, there exists $v_0\in K$ such that $r=\langle v_0,x\rangle$ and $s=\langle v_0,y\rangle$, which implies that $|s|<1$ and $h_{TK}(1,a_j)=r+a_js\leq \lambda(s)+a_js\leq h_{TK}(1,a_j)$.  In particular, $r=\lambda(s)>0$ and hence $\cup_{j=1}^m F(TK,(1,a_j))\subset (0,\infty)\times\mathbb{R}$. It follows by Lemma~\ref{hanner-images} that $U^K_\lambda(x,y)$ is contained in a
proper face of $K$. 

$\textbf{Step 2.}$ Proof of  $(2)\Rightarrow (1)$.
 
Assume $S_\lambda^K(y)=K$ for every $y\in K^\circ$. By John's theorem (see, e.g., \cite[Theorem~3.1]{Ball}) and Lemma \ref{basic lemma equality} (2), w.l.o.g.,  we may suppose that $B_2^n\subset K$ and there are
$n$ independent unit vectors $u_1,\ldots,u_n$ with $h_K(u_1)=\cdots=h_K(u_n)=1$.
For $j=1,\ldots,n$, by $\lambda(-1)=\lambda(1)=0$ and $u_j\in K$, we have $|\langle u_j, x\rangle|\leq \max\{\lambda(1),\lambda(-1)\}=0$ for any $x\in L_{\lambda}^K(u_j)$.

Let us show that $L_\lambda^K(u_j)=\{0\}$. Otherwise, choose $x\in L_\lambda^K(u_j)\backslash\{0\}$. It follows that $tu_j+\sqrt{1-t^2}\,x/|x|\in B_2^n\subset K$ for every $t\in [-1,1]$, which implies that 
\begin{align*}
    \langle tu_j+\sqrt{1-t^2}\,x/|x|,x\rangle\leq \lambda(\langle tu_j+\sqrt{1-t^2}\,x/|x|,u_j\rangle),\quad \forall t\in [-1,1].
\end{align*}
Since $\langle u_j, x\rangle=0$, one deduces that $|x|\leq\inf\limits_{t\in(-1,1)}\frac{\lambda(t)}{\sqrt{1-t^2}}=0$, which contradicts $x\neq 0$. Thus, $L_\lambda^K(u_j)=\{0\}$ and hence,  by Lemma \ref{CL},  
\begin{align*} K=S_\lambda^K(u_j)=\conv\{\{0\}\cup U^K_\lambda(0,u_j) \}=\conv\{F(K,u_j)\cup F(K,-u_j)\}.
\end{align*}
Now, for $v\in\ext K$ and $j\in\{1,\ldots,n\}$,  $v\in F(K,u_j)\cup F(K,-u_j)$ and hence $|\langle v,u_j\rangle|=1$, so $K$ has at most
$2^n$ extreme points and is a polytope.

Let $F$ be a proper face of $K$. It suffices to prove that $K\cap\lin F=\conv(F\cup(-F))$ by Theorem \ref{face-condition}. Since each proper face of a polytope is a support set (see, e.g., \cite[Corollary~2.4.2]{Schneider}), there is $y_0\in \rn$ such that $F=F(K,y_0)$ and $h_K(y_0)=1$. In particular, $y_0\in K^{\circ}$ and $L_{\lambda}^K(y_0)\subset F^{\perp}$ by Lemma \ref{CL}. 

Now, for $p\in K\cap \lin F$, $S^K_{\lambda}(y_0)=K$ implies that there exists $x_0\in L^K_{\lambda}(y_0)$ such that $p\in \conv(\{0\}\cup U^K_\lambda(x_0,y_0))$. Write $p=\sum_ja_j v_j$ with $v_j\in U^K_{\lambda}(x_0,y_0)$,
$a_j\geq0$ and $\sum_ja_j\leq1$. By $L_{\lambda}^K(y_0)\subset F^{\perp}$, it follows that $0=\langle p,x_0\rangle=\sum_ja_j\lambda(\langle v_j,y_0\rangle).$
Since $\lambda>0$ on $(-1,1)$ and $\lambda(1)=\lambda(-1)=0$,  $a_j\neq 0$ implies $v_j\in F\cup(-F)$. This gives $K\cap \lin F\subset\conv(F\cup(-F))$, which yields $K\cap\lin F=\conv(F\cup(-F))$.
\end{proof}
\begin{rem}
The assumption $\inf_{t\in(-1,1)}\frac{\lambda(t)}{\sqrt{1-t^2}}=0$ in Theorem~\ref{thm:coverage} cannot be omitted.
Indeed, let $K=B_2^n$ with $n\geq2$ and
$\lambda(t)=\sqrt{1-t^2}$. 
For all $y\in B_2^n$ and $v\in\s$,
\[
    L_\lambda^{B_2^n}(y)=(I-yy^t)^{1/2}B_2^n
    \qquad\text{and}\qquad
    h_{L_\lambda^{B_2^n}(y)}(v)=\lambda(\langle v,y\rangle).
\]
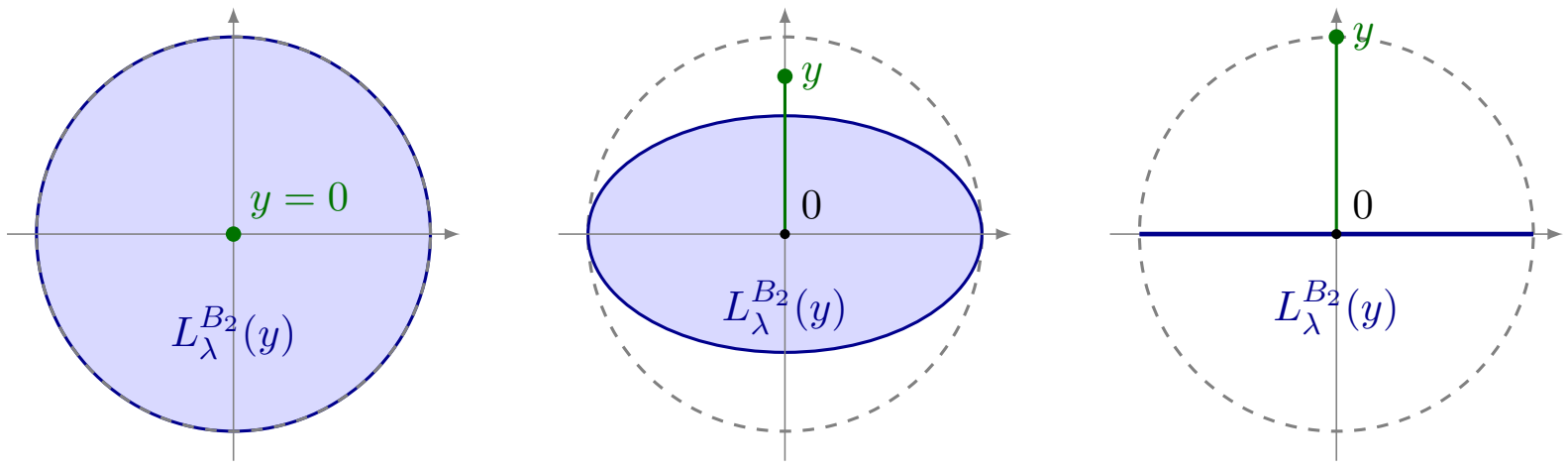
\begin{figure}[H]
\centering
\resizebox{0.65\textwidth}{!}{%
\begin{tikzpicture}[
    x=1.8cm,y=1.8cm,
    >=latex,
    font=\small,
    axis/.style={->,gray,thin},
    body/.style={gray,thick,dashed},
    region/.style={draw=blue!55!black,
                   fill=blue!15,thick},
    point/.style={green!45!black}
]

\begin{scope}

    \path[region] (0,0) circle (1);

    \draw[body] (0,0) circle (1);

    \draw[axis] (-1.15,0)--(1.15,0);
    \draw[axis] (0,-1.15)--(0,1.15);

    \fill[point] (0,0) circle (2pt);
    \node[point,above right] at (0,0) {$y=0$};

    \node[blue!55!black] at (0,-0.5)
        {$L_\lambda^{B_2}(y)$};

    \node at (0,-1.4) {$(a)\quad |y|=0$};

\end{scope}

\begin{scope}[shift={(2.8,0)}]

    \draw[body] (0,0) circle (1);

    \path[region] (0,0) ellipse (1 and 0.6);

    \draw[axis] (-1.15,0)--(1.15,0);
    \draw[axis] (0,-1.15)--(0,1.15);

    \draw[point,thick] (0,0)--(0,0.8);
    \fill[point] (0,0.8) circle (2pt);
    \node[point,right] at (0,0.8) {$y$};

    \fill (0,0) circle (1.3pt);
    \node[above right] at (0,0) {$0$};

    \node[blue!55!black] at (0,-0.37)
        {$L_\lambda^{B_2}(y)$};

    \node at (0,-1.4) {$(b)\quad |y|=0.8$};

\end{scope}

\begin{scope}[shift={(5.6,0)}]

    \draw[body] (0,0) circle (1);

    \draw[axis] (-1.15,0)--(1.15,0);
    \draw[axis] (0,-1.15)--(0,1.15);

    \draw[blue!55!black,very thick]
        (-1,0)--(1,0);

    \draw[point,thick] (0,0)--(0,1);
    \fill[point] (0,1) circle (2pt);
    \node[point,right] at (0,1) {$y$};

    \fill (0,0) circle (1.3pt);
    \node[above right] at (0,0) {$0$};

    \node[blue!55!black] at (0,-0.37)
        {$L_\lambda^{B_2}(y)$};

    \node at (0,-1.4) {$(c)\quad |y|=1$};

\end{scope}

\end{tikzpicture}%
}
\end{figure}
Hence, for all $y\in B_2^n$ and $v\in\s$, there exists
$x\in L_\lambda^{B_2^n}(y)$ such that
$v\in U_\lambda^{B_2^n}(x,y)$.
Consequently, $S_\lambda^{B_2^n}(y)=B_2^n$ for every
$y\in B_2^n$, although $B_2^n$ is not a Hanner polytope.
\end{rem}

\vskip 20pt
\section{\bf A lower bound for the weighted integral}
\label{4}
\vskip 10pt

Throughout this section, let $K\subset\rn$ be an origin-symmetric
convex body, let $0\leq\tau<1$, and let $\lambda\in C([-1,1])$
be strictly concave with $\lambda(1)=-\lambda(-1)$. Define
\begin{align*}
    D_\lambda=\{s+it:-1<t<1,\ -\lambda(-t)<s<\lambda(t)\}.
\end{align*}
Note that $\lambda(t)>\lambda(1)t$ for $t\in(-1,1)$ since $\lambda$ is strictly concave with $\lambda(1)=-\lambda(-1)$. Thus, 
$D_\lambda$ is a bounded origin-symmetric convex domain containing the
origin, whose boundary consists of the two arcs
\begin{align*}
    \{\lambda(t)+it:t\in[-1,1]\}\quad\text{and}\quad
    \{-\lambda(-t)+it:t\in[-1,1]\}.
\end{align*}
By Lemma~\ref{conformal}, there exists a unique conformal bijection
$\Phi:\mathbb D\to D_\lambda$ with $\Phi(0)=0$ and
$\Phi(i)=\lambda(1)+i$, where we use the same notation for its continuous extension to $\overline{\mathbb D}$. Moreover, $\Phi$ is odd.
Since $\Phi$ preserves the boundary orientation, there exists a 
strictly increasing continuous function $\theta:[-1,1]\to[-\pi/2,\pi/2]$ such that
\begin{align*}
    \Phi(e^{i\theta(t)})=\lambda(t)+it,\;t\in[-1,1],\quad
    \theta(-1)=-\frac\pi2,\quad\theta(1)=\frac\pi2.
\end{align*}

\begin{thm}
\label{general-lambda-integral}
Suppose that the above defined  function $\theta\in C^1((-1,1))$ and let 
\begin{align*}
c=\inf_{t\in(-1,1)}\frac{\pi}{2(1-\tau t)\theta'(t)}.
\end{align*}
Then
\begin{equation*}
    \int_{K^\circ}\int_{S_\lambda^K(y)}
    \frac{\dd p\dd y}{(1-\tau\langle p,y\rangle)^{n+1}}\geq \frac{(4c)^n}{n!}.
\end{equation*}
\end{thm}
The proof of Theorem~\ref{general-lambda-integral} requires two lemmas. The first corresponds to the disjointness result in the proof of \cite[Proposition~6.1]{OAI2}, and the second is a special case of \cite[Lemma~5.1]{OAI2}. For the convenience of readers, we include modified proofs for these lemmas.

Let $K$ be a polytope with
$\vertices K=\{\pm v_1,\ldots,\pm v_m\}$.
Following \cite[Sections~5 and~6]{OAI2}, for each
$I\subset\{1,\ldots,m\}$ with $|I|=n$ and
$\{v_i:i\in I\}$ linearly independent, let $B_I$
be the matrix with rows $v_i^t$, $i\in I$, in increasing index order.
For $\sigma\in\{-1,1\}^I$ and $y\in K^\circ$,
let $x_{I,\sigma}(y)$ be the unique solution of
\begin{align*}
    \langle\sigma_i v_i,x_{I,\sigma}(y)\rangle
    =\lambda(\langle\sigma_i v_i,y\rangle),\quad i\in I,
\end{align*}
and let
\begin{align*}
    T_{I,\sigma}=\conv\bigl(\{0\}\cup\{\sigma_i v_i:i\in I\}\bigr).
\end{align*}
The sums over $I$ below are taken over all such subsets, and the sums
over $\sigma$ over all elements of $\{-1,1\}^I$.

\begin{lem}
\label{general-simplex-properties}
Let $K$ be a polytope. For almost every $y\in K^\circ$, the simplices
$T_{I,\sigma}$ with $x_{I,\sigma}(y)\in L_\lambda^K(y)$ have pairwise
disjoint interiors.
\end{lem}
\begin{proof}
Fix two distinct pairs $(I,\sigma)$ and $(I',\sigma')$ such that
$\intt T_{I,\sigma}\cap\intt T_{I',\sigma'}\ne\emptyset$, and let $E$
be the set of all $y\in\intt K^\circ$ for which
$x=x_{I,\sigma}(y)$ and $x'=x_{I',\sigma'}(y)$ belong to
$L_\lambda^K(y)$. Thus, it suffices to show that $|E|_n=0$.

For $y\in E$,  Lemma~\ref{basic lemma equality} (1) gives 
\begin{align*}
    T_{I,\sigma}\subset N_{L_\lambda^K(y)}(x)\quad\text{and}\quad
    T_{I',\sigma'}\subset N_{L_\lambda^K(y)}(x').
\end{align*}
which implies $x=x'$ by $\intt T_{I,\sigma}\cap\intt T_{I',\sigma'}\ne\emptyset$.  Since the pairs $(I,\sigma)$ and $(I',\sigma')$ are distinct, the union
of the nonzero vertices of $T_{I,\sigma}$ and $T_{I',\sigma'}$ contains at least $n+1$
distinct vertices of $K$. Choose from this union a linearly dependent
set $\{w_1,\ldots,w_r\}$ of smallest cardinality. Then $r\geq2$, and
any $r-1$ of these vectors are linearly independent. In particular,
there exist $b_j\ne0$, $j=1,\ldots,r$, such that
\begin{align*}
    \sum_{j=1}^r b_jw_j=0.
\end{align*}
If $r\geq3$, at least two coefficients have the same sign. If $r=2$,
the distinct vertices are opposite. Hence, w.l.o.g., we may assume that
$b_1,b_2>0$. Since $w_1,w_3,\ldots,w_r$ are linearly independent,
there exists $u\in\rn$ such that $\langle w_1,u\rangle=1$ and
$\langle w_j,u\rangle=0$ for $j=3,\ldots,r$. Moreover, $\langle w_2,u\rangle=-b_1/b_2$.

Let $H(y)=\sum_{j=1}^r b_j\lambda(\langle w_j,y\rangle)$ for
$y\in\intt K^\circ$. Since $w_j\in U_\lambda^K(x,y)$ for $y\in E$,
we have
\begin{align*}
    H(y)=\sum_{j=1}^r b_j\langle w_j,x\rangle=0,
    \quad y\in E.
\end{align*}
On the other hand, for any $y_0\in u^\perp$ and any $s\in\mathbb R$
with $y_0+su\in\intt K^\circ$,
\begin{align*}
    H(y_0+su)&=b_1\lambda(\langle w_1,y_0\rangle+s)
    +b_2\lambda(\langle w_2,y_0\rangle-b_1s/b_2)+\sum_{j=3}^r b_j\lambda(\langle w_j,y_0\rangle).
\end{align*}
Since $b_1,b_2>0$ and $\lambda$ is strictly concave, this function is
strictly concave on the interval $\{s:y_0+su\in\intt K^\circ\}$. Thus,
it has at most two zeros and hence
Fubini's theorem gives
\begin{align*}
    |E|_n\leq|\{y\in\intt K^\circ:H(y)=0\}|_n=0,
\end{align*}
which completes the proof.
\end{proof}

 For each subset $I$ and
$\bm{\theta}=(\theta_i)_{i\in I}\in[-\pi/2,3\pi/2)^I$, define
\begin{align*}
    Z_I(\bm{\theta})&=B_I^{-1}\bigl(\Phi(e^{i\theta_i})\bigr)_{i\in I}\enspace\text{and}\enspace
    A_I=\{\bm{\theta}\in[-\pi/2,3\pi/2)^I:
    \langle v_j,Z_I(\bm{\theta})\rangle\in\overline{D_\lambda},
    \ j=1,\ldots,m\}.
\end{align*}

\begin{lem}
\label{general-finite-boundary}
Let $K$ be a polytope. Then $\sum_I |A_I|_n\geq(2\pi)^n$.
\end{lem}
\begin{proof}
Define $\Omega=\{z\in\mathbb C^n:\langle v_j,z\rangle\in D_\lambda,\ j=1,\ldots,m\}$, 
\begin{align*}
    h_j(z)=\Phi^{-1}(\langle v_j,z\rangle),\quad j=1,\ldots,m\quad\text{and}\quad\psi_k(z)=\sum_{j=1}^m|h_j(z)|^{2k},\quad z\in \Omega,
\end{align*}
where $k\geq2$ is an integer. Then $\psi_k\in C^{\infty}(\Omega)$ and $\psi_k\geq1$ on $\partial\Omega$. Since $\Phi^{-1}$ is holomorphic and
one-to-one with $\Phi^{-1}(0)=0$, the functions $h_j$ are holomorphic
on $\Omega$ and their
only common zero is $0$, as $v_1,\ldots,v_m$ span $\rn$. In particular, $\psi_k(z)=0$ if and only if $z=0$.

\textbf{Step 1.} We prove that
\begin{align*}
    \int_{\{\psi_k<1\}}(dd^c\psi_k)^n\geq(2(k-1))^n.
\end{align*}

To this end,  for $r>0$, define
\begin{align*}
    u_r(z)=\log\big(\psi_k(z)+r|z|^{2(k-1)}\big),\quad z\in \Omega\backslash\{0\}.
\end{align*}
We claim that $dd^c\psi_k\geq0$ on $\Omega$ and $dd^cu_r\geq0$ on $\Omega\backslash\{0\}$. Indeed, for  $F=\sum_\ell|f_\ell|^2$, where $f_\ell$ are holomorphic, direct differentiation and the Cauchy-Schwarz
inequality give
\begin{align*}
    \sum_{a,b=1}^n F_{z_a\bar z_b}\xi_a\overline{\xi_b}
    &=\sum_\ell|df_\ell(\xi)|^2\geq0,\\
    \sum_{a,b=1}^n(\log F)_{z_a\bar z_b}\xi_a\overline{\xi_b}
    &=\frac{F\sum_\ell|df_\ell(\xi)|^2-
    |\sum_\ell\overline{f_\ell}\,df_\ell(\xi)|^2}{F^2}\geq0
\end{align*}
for $\xi\in\mathbb C^n$ at points where $F>0$. In particular,
$dd^c\psi_k\geq0$ on $\Omega$ and $dd^cu_r\geq0$ on $\Omega\backslash\{0\}$.

On $\Omega\backslash\{0\}$, we have
\begin{align*}
    d^c\psi_k&=\psi_k\,d^c\log\psi_k\quad\text{and}\quad
    dd^c\psi_k=\psi_k\,dd^c\log\psi_k
    +d\psi_k\wedge d^c\log\psi_k.
\end{align*}
Let $s\in(0,1)$ be a regular value of $\psi_k$. Since the pullback of $d\psi_k$ to the smooth hypersurface $\{\psi_k=s\}$ vanishes, it follows by Stokes' formula that
\begin{align*}
    \int_{\{\psi_k<s\}}(dd^c\psi_k)^n
    =\int_{\{\psi_k=s\}}d^c\psi_k\wedge(dd^c\psi_k)^{n-1}=s^n\int_{\{\psi_k=s\}}d^c(\log\psi_k)\wedge(dd^c\log\psi_k)^{n-1}.
\end{align*}
As $r\to0^+$, $u_r\to\log\psi_k$ in $C^2$ on a neighborhood of the compact set $\{\psi_k=s\}$. Thus,
\begin{align*}
    \int_{\{\psi_k<s\}}(dd^c\psi_k)^n
    =s^n\lim_{r\to0^+}\int_{\{\psi_k=s\}}d^cu_r\wedge(dd^cu_r)^{n-1}.
\end{align*}

Recall that $\psi_k(z)=0$ if and only if $z=0$. Thus,  $r\overline B_{2n}\subset\{\psi_k<s\}$ for sufficiently small $r>0$,.
By Stokes' formula on $\{\psi_k<s\}\backslash r\overline B_{2n}$ and $dd^cu_r\geq0$ on $\Omega\backslash\{0\}$,
\begin{align*}
    &\int_{\{\psi_k=s\}}d^cu_r\wedge(dd^cu_r)^{n-1}
    -\int_{r\mathbb S^{2n-1}}d^cu_r\wedge(dd^cu_r)^{n-1}=\int_{\{\psi_k<s\}\backslash r\overline B_{2n}}(dd^cu_r)^n
    \geq0.
\end{align*}
On the other hand, as $r\to0^+$,
\begin{align*}
    u_r(r\zeta)-(2k-1)\log r
    &=\log\left(|\zeta|^{2(k-1)}
    +r\sum_{j=1}^m\left|\frac{h_j(r\zeta)}{r}\right|^{2k}\right)\longrightarrow(k-1)\log|\zeta|^2
\end{align*}
in $C^2$ on an annulus about $\mathbb S^{2n-1}$. Indeed, since
$\Phi^{-1}(0)=0$, the Taylor expansion of $\Phi^{-1}$ gives that
$r^{-1}h_j(r\zeta)\to (\Phi^{-1})'(0)\langle v_j,\zeta\rangle$ in $C^2$ on
this annulus, and $|\zeta|^{2(k-1)}$ is bounded away from zero there.
Therfore,  using the preceding inequality and limit, we obtain
\begin{align*}
    \int_{\{\psi_k<s\}}(dd^c\psi_k)^n
    &=s^n\lim_{r\to0^+}\int_{\{\psi_k=s\}}d^cu_r\wedge(dd^cu_r)^{n-1}\\*
    &\geq s^n\lim_{r\to0^+}\int_{r\mathbb S^{2n-1}}d^cu_r\wedge(dd^cu_r)^{n-1}\\
    &=s^n\int_{\mathbb S^{2n-1}}d^c((k-1)\log|z|^2)
    \wedge(dd^c((k-1)\log|z|^2))^{n-1}\\
    &=s^n\int_{\mathbb S^{2n-1}}d^c((k-1)|z|^2)
    \wedge(dd^c((k-1)|z|^2))^{n-1}\\
    &=s^n\int_{B_{2n}}(dd^c((k-1)|z|^2))^n
    =(2s(k-1))^n.
\end{align*}
Now, by Sard's theorem (see, e.g., \cite[Lemma~13.15]{Maggi}), we may choose a sequence
of regular values $s$ increasing to $1$, which completes the proof of Step 1 by  $dd^c\psi_k\geq0$.

\textbf{Step 2.} Proof of Lemma \ref{general-finite-boundary}.

 Since $h_j$ is holomorphic,
direct differentiation gives $dd^c|h_j|^{2k}
    =\frac{ik^2}{\pi}|h_j|^{2k-2}
    dh_j\wedge d\overline{h_j}$.
In particular,  we have $(dd^c|h_j|^{2k})^2=0$.
Moreover, let $J$ be an $n$-element subset of
$\{1,\ldots,m\}$ for which the vectors $v_j$, $j\in J$,
are linearly dependent. Since
\begin{align*}
    dh_j=(\Phi^{-1})'(\langle v_j,z\rangle)
    \sum_{a=1}^n(v_j)_a\,dz_a,
\end{align*}
it follows that $\bigwedge_{j\in J}dh_j=0$ and hence $\bigwedge_{j\in J}dd^c|h_j|^{2k}=0$.
Thus,  we obtain
\begin{align}
\label{expansion}
    (dd^c\psi_k)^n
    =\left(\sum_{j=1}^m dd^c|h_j|^{2k}\right)^n=n!\sum_I\bigwedge_{i\in I}dd^c|h_i|^{2k}.
\end{align}

For each $I$, write $h_i=r_i^{\frac{1}{2k}} e^{i\theta_i}$, where $r_i\geq 0$ and $\theta_i\in[-\pi/2,3\pi/2)$. It follows by direct computation that
\begin{align*}
    dd^c|h_i|^{2k}
    =\frac{ik^2}{\pi}|h_i|^{2k-2}
    dh_i\wedge d\overline{h_i}=\frac{k}{\pi}dr_i\wedge d\theta_i.
\end{align*}
Thus, 
$\bigwedge_{i\in I}dd^c|h_i|^{2k}$ corresponds to the positive measure $(k/\pi)^n\dd \bm{r}\dd\bm{\theta}$.

Let $\Delta_I=\left\{\bm{r}=(r_i)_{i\in I}\in(0,\infty)^n:
    \sum_{i\in I}r_i<1\right\}$ and define
\begin{align*}
    Z_{I,k}(\bm{r},\bm{\theta})
    =B_I^{-1}\bigl(
    \Phi(r_i^{1/(2k)}e^{i\theta_i})
    \bigr)_{i\in I},\quad \bm{r}\in\Delta_I,\; \bm{\theta}\in[-\pi/2,3\pi/2)^I.
\end{align*}
For $h_i(z)=r_i^{\frac{1}{2k}} e^{i\theta_i}$, we have
$r_i=|h_i(z)|^{2k}$. If $\psi_k(z)<1$, then
\begin{align*}
    \sum_{i\in I}r_i
    =\sum_{i\in I}|h_i(z)|^{2k}
    \leq\psi_k(z)<1\quad \text{and}\quad Z_{I,k}(\bm{r},\bm{\theta})\in\Omega.
\end{align*}
Therefore, by the change of variables,
\begin{align*}
    \int_{\{\psi_k<1\}}
    \bigwedge_{i\in I}dd^c|h_i|^{2k}
    \leq\left(\frac{k}{\pi}\right)^n
    \int_{[-\pi/2,3\pi/2)^I}\int_{\Delta_I}
    \mathbf1_\Omega(Z_{I,k}(\bm{r},\bm{\theta}))
    \dd \bm{r} \dd\bm{\theta}.
\end{align*}
Together with  Equation \eqref{expansion} and Step 1, this yields
\begin{align}
\label{estimate}
     n!\left(\frac{k}{\pi}\right)^n
    \sum_I\int_{[-\pi/2,3\pi/2)^I}\int_{\Delta_I}
    \mathbf1_\Omega(Z_{I,k}(\bm{r},\bm{\theta}))
    \dd \bm{r} \dd\bm{\theta}\geq \int_{\{\psi_k<1\}}(dd^c\psi_k)^n\geq (2(k-1))^n.
\end{align}

For each $\bm{r}\in\Delta_I$, we have
$r_i^{1/(2k)}\to1$ as $k\to\infty$.
Since $\Phi$ is continuous on $\overline{\mathbb D}$,
it follows that $Z_{I,k}(\bm{r},\bm{\theta})\to
    B_I^{-1}\bigl(\Phi(e^{i\theta_i})\bigr)_{i\in I}
    =Z_I(\bm{\theta})$ as $k\to\infty$.
Thus, if $Z_{I,k}(\bm{r},\bm{\theta})\in\Omega$ for infinitely many $k$, then, by the definition of $\Omega$, we have $\langle v_j,Z_I(\bm{\theta})\rangle
    \in\overline{D_\lambda},\;j=1,\ldots,m$, and hence $\bm{\theta}\in A_I$. Consequently,
\begin{align*}
    \limsup_{k\to\infty}
    \mathbf1_\Omega(Z_{I,k}(\bm{r},\bm{\theta}))
    \leq\mathbf1_{A_I}(\bm{\theta}),
\end{align*}
which implies by Fatou's lemma that
\begin{align*}
    &\limsup_{k\to\infty}
    \int_{[-\pi/2,3\pi/2)^I}\int_{\Delta_I}
    \mathbf1_\Omega(Z_{I,k}(\bm{r},\bm{\theta}))
    \dd \bm{r} \dd\bm{\theta}\\
    &\qquad\leq \int_{[-\pi/2,3\pi/2)^I}\int_{\Delta_I}\limsup_{k\to\infty}
    \mathbf1_\Omega(Z_{I,k}(\bm{r},\bm{\theta}))
    \dd \bm{r} \dd\bm{\theta}
    \\
    &\qquad\leq \int_{[-\pi/2,3\pi/2)^I}\int_{\Delta_I}\mathbf1_{A_I}(\bm{\theta})
    \dd \bm{r} \dd\bm{\theta}
    =\frac{1}{n!}|A_I|_n,
\end{align*}
where the last equality follows from
$|\Delta_I|_n=1/n!$. Together with Inequality \eqref{estimate}, it yields
\begin{align*}
    \sum_I|A_I|_n&\geq n!\sum_I\limsup_{k\to\infty}
    \int_{[-\pi/2,3\pi/2)^I}\int_{\Delta_I}
    \mathbf1_\Omega(Z_{I,k}(\bm{r},\bm{\theta}))
    \dd \bm{r} \dd\bm{\theta}
    \\
    &\geq  n!\limsup_{k\to\infty}\sum_I
    \int_{[-\pi/2,3\pi/2)^I}\int_{\Delta_I}
    \mathbf1_\Omega(Z_{I,k}(\bm{r},\bm{\theta}))
    \dd \bm{r} \dd\bm{\theta}
    \\
    &\geq  \limsup_{k\to\infty}(\frac{2(k-1)\pi}{k})^n=(2\pi)^n,
\end{align*}
which completes the proof.
\end{proof}

We are now ready to prove Theorem~\ref{general-lambda-integral}.

\begin{proof}[Proof of Theorem~\ref{general-lambda-integral}]
It suffices to prove this theorem for polytopes. Indeed, assume that Theorem~\ref{general-lambda-integral} holds true for polytopes. Let $K_j$ be a sequence of origin-symmetric polytopes converging to
$K$ in the Hausdorff metric. Let $\mathcal C_K=\{(p,y):p\in S_\lambda^K(y),\ y\in K^\circ\}$.
We claim that if $(p_j,y_j)\in\mathcal C_{K_j}$ and
$(p_j,y_j)\to(p,y)$, then $(p,y)\in\mathcal C_K$.

Since $p_j\in S_\lambda^{K_j}(y_j)$, there exists
$x_j\in L_\lambda^{K_j}(y_j)$ such that
$p_j\in\conv(\{0\}\cup U_\lambda^{K_j}(x_j,y_j))$.
By Carath{\'e}odory's theorem (see, e.g., \cite[Theorem 1.1.4]{Schneider}), there exist
$v_{j,1},\ldots,v_{j,n+1}\in K_j$ and $a_{j,\ell}\geq0$,
$\ell=1,\ldots,n+1$, such that
\begin{align*}
    p_j=\sum_{\ell=1}^{n+1}a_{j,\ell}v_{j,\ell},\quad
    \sum_{\ell=1}^{n+1}a_{j,\ell}\leq1,\quad a_{j,\ell}\bigl(\langle v_{j,\ell},x_j\rangle
    -\lambda(\langle v_{j,\ell},y_j\rangle)\bigr)=0,\quad
    \ell=1,\ldots,n+1,
\end{align*}
W.l.o.g,  we may assume that
$x_j\to x$, $v_{j,\ell}\to v_\ell\in K$, and
$a_{j,\ell}\to a_\ell\geq0$ for $\ell=1,\ldots,n+1$.
It follows that $y\in K^\circ$ and $x\in L_\lambda^K(y)$.
Moreover, taking limits in the above representation of
$p_j$  yields
 $p\in\conv(\{0\}\cup U_\lambda^K(x,y))\subset S_\lambda^K(y)$,
which proves the claim. In particular,
\begin{align*}
    \limsup_{j\to\infty}\mathbf1_{\mathcal C_{K_j}}(p,y)
    \leq\mathbf1_{\mathcal C_K}(p,y),\quad (p,y)\in\mathbb R^{2n}.
\end{align*}
Thus, it follows by Fatou's lemma and the assumption that
\begin{align*}
    \int_{K^\circ}\int_{S_\lambda^K(y)}
    \frac{\dd p\dd y}{(1-\tau\langle p,y\rangle)^{n+1}}
    =\int_{\mathcal C_K}\frac{\dd p\dd y}{(1-\tau\langle p,y\rangle)^{n+1}}\geq\limsup_{j\to\infty}\int_{\mathcal C_{K_j}}
    \frac{\dd p\dd y}{(1-\tau\langle p,y\rangle)^{n+1}}\geq\frac{(4c)^n}{n!}.
\end{align*}

In the following, we prove the theorem for polytopes.

Suppose that $K$ is a polytope with
$\vertices K=\{\pm v_1,\ldots,\pm v_m\}$. 
 For each $\sigma\in\{-1,1\}^I$, define
$\bm{\theta}_\sigma:(-1,1)^I\to[-\pi/2,3\pi/2)^I$ by
\begin{align*}
\bm{\theta}_\sigma(\bm{t})=\big(\theta(t_i)+\frac{1-\sigma_i}{2}\pi\big)_{i\in I},\quad \bm{t}=(t_i)_{i\in I}\in (-1,1)^I.
\end{align*}
Since $\theta$ maps $(-1,1)$ bijectively onto
$(-\pi/2,\pi/2)$, we have
\begin{align*}
    \bm{\theta}_\sigma((-1,1)^I)
    =\prod_{i\in I}
    \left(-\frac{\sigma_i\pi}{2},
    \pi-\frac{\sigma_i\pi}{2}\right).
\end{align*}
These sets are pairwise disjoint for distinct $\sigma\in\{-1,1\}^I$, and their union differs from $[-\pi/2,3\pi/2)^I$ only by a set of measure zero.
Thus, by the change of variables
$\bm{\theta}=\bm{\theta}_\sigma(\bm{t})$, 
\begin{align}
\label{AI}
    |A_I|_n
    =\int_{[-\pi/2,3\pi/2)^I}\mathbf1_{A_I}(\bm{\theta})\dd\bm{\theta}=\sum_\sigma\int_{(-1,1)^I}
      \mathbf1_{A_I}(\bm{\theta}_\sigma(\bm{t}))
      \prod_{i\in I}\theta'(t_i)\dd\bm{t}.
\end{align}

For fixed $\sigma$ and $\bm{t}\in(-1,1)^I$, let
$\bm{\theta}=(\theta_i)_{i\in I}=\bm{\theta}_\sigma(\bm{t})$ and write
$Z_I(\bm{\theta})=x+iy$. Recall that $\Phi(e^{i\theta(t)})=\lambda(t)+it$ for $t\in[-1,1]$
and that $\Phi$ is odd. Since
$e^{i\theta_i}=\sigma_i e^{i\theta(t_i)}$, we have
\begin{align*}
    \langle v_i,x\rangle+i\langle v_i,y\rangle
    &=\Phi(e^{i\theta_i})
    =\sigma_i(\lambda(t_i)+it_i),\quad i\in I,
\end{align*}
which yields that $x=x_{I,\sigma}(y)$ if $y\in K^\circ$. Moreover,
by the definitions of $A_I$ and $D_\lambda$,
\begin{align*}
    \bm{\theta}_\sigma(\bm{t})\in A_I
    \ &\Longleftrightarrow\
    \langle v_j,x\rangle+i\langle v_j,y\rangle
    \in\overline{D_\lambda},\quad j=1,\ldots,m\\
    &\Longleftrightarrow\
    \begin{cases}
        |\langle v_j,y\rangle|\leq1,\\
        -\lambda(-\langle v_j,y\rangle)\leq\langle v_j,x\rangle
        \leq\lambda(\langle v_j,y\rangle),
    \end{cases}\quad j=1,\ldots,m
    \\
    &\Longleftrightarrow\;
    y\in K^\circ\ \text{and}\ x_{I,\sigma}(y)\in L_\lambda^K(y).
\end{align*}

We now make the change of variables
\begin{align*}
    \bm{t}=(\langle\sigma_i v_i,y\rangle)_{i\in I}
    =\operatorname{diag}(\sigma_i)_{i\in I} B_Iy.
\end{align*}
This map is invertible and has absolute determinant $|\det B_I|$,
since $|\sigma_i|=1$ for every $i\in I$. The inverse image of
$(-1,1)^I$ is the set
$\{y\in\rn:|\langle v_i,y\rangle|<1,\ i\in I\}$, which contains
$\intt K^\circ$. Thus, by the preceding equivalence and Equation \eqref{AI}, it follows that
\begin{align}
\label{AI2}
    |A_I|_n
    =|\det B_I|\sum_\sigma\int_{K^\circ}
      \mathbf1_{L_\lambda^K(y)}(x_{I,\sigma}(y))
      \prod_{i\in I}\theta'(\langle\sigma_i v_i,y\rangle)\dd y.
\end{align}

On the other hand, 
for $y\in K^\circ$ and $p\in\rn$ with $1-\tau\langle p,y\rangle>0$, let
\begin{align*}
    Q_y(p)=\frac{p}{1-\tau\langle p,y\rangle}.
\end{align*}
This domain contains $K$ since $1-\tau\langle p,y\rangle\geq1-\tau>0$
for every $p\in K$. Moreover, $\det\nabla Q_y(p)=(1-\tau\langle p,y\rangle)^{-n-1}$ and the map $Q_y$ has inverse
$Q_y^{-1}(q)=q/(1+\tau\langle q,y\rangle)$ on
$\{q:1+\tau\langle q,y\rangle>0\}$. 
Since
$Q_y(T_{I,\sigma})$ is the simplex with vertices $0$ and
$\sigma_i v_i/(1-\tau\langle\sigma_i v_i,y\rangle)$, $i\in I$,  the change of variables  gives
\begin{align*}
    \int_{T_{I,\sigma}}\frac{\dd p}{(1-\tau\langle p,y\rangle)^{n+1}}
    &=|Q_y(T_{I,\sigma})|_n
    =\frac{|\det B_I|}{n!\prod_{i\in I}(1-\tau\langle\sigma_i v_i,y\rangle)},
\end{align*}
Together with Lemma~\ref{general-simplex-properties},  the definition of $c$,  Equation \eqref{AI2} and Lemma \ref{general-finite-boundary}, this implies 
\begin{align*}
    \int_{K^\circ}\int_{S_\lambda^K(y)}
    \frac{\dd p\dd y}{(1-\tau\langle p,y\rangle)^{n+1}}&\geq \int_{K^\circ}
    \sum_{\substack{I,\sigma\\x_{I,\sigma}(y)\in L_\lambda^K(y)}}
    \int_{T_{I,\sigma}}
    \frac{\dd p}{(1-\tau\langle p,y\rangle)^{n+1}}\dd y
    \\
    &= \frac{1}{n!}\sum_{I,\sigma}|\det B_I|
    \int_{K^\circ}\frac{\mathbf1_{L_\lambda^K(y)}(x_{I,\sigma}(y))}
    {\prod_{i\in I}(1-\tau\langle\sigma_i v_i,y\rangle)}\dd y
    \\
    &\geq \frac{(2c)^n}{n!(\pi)^n}\sum_{I,\sigma}|\det B_I|
    \int_{K^\circ}\mathbf1_{L_\lambda^K(y)}(x_{I,\sigma}(y))
    \prod_{i\in I}\theta'(\langle\sigma_i v_i,y\rangle)\dd y
    \\
    &= \frac{(2c)^n}{n!(\pi)^n}\sum_I|A_I|_n\geq \frac{(4c)^n}{n!},
\end{align*}
which completes the proof.
\end{proof}

\vskip 20pt
\section{\bf Proof of Theorem \ref{1.1}}
\label{5}
\vskip 10pt
In this section, we construct $\lambda$ such that Theorem~\ref{general-lambda-integral}
gives the sharp lower bound. We first determine the largest value
of $c$ permitted by the condition on $\theta'$ in Theorem~\ref{general-lambda-integral}.

For $0\leq\tau<1$ and $t\in [-1,1]$, let
\[
    c_\tau=
    \begin{cases}
        \dfrac{\arctanh\tau}{\tau},&\tau>0,\\[6pt]
        1,&\tau=0,
    \end{cases}
    \quad\text{and}\quad
    \theta_\tau(t)=
    \begin{cases}
        -\dfrac{\pi}{2\arctanh\tau}
        \log\biggl(\dfrac{1-\tau t}{\sqrt{1-\tau^2}}\biggr),&\tau>0,\\[6pt]
        \dfrac{\pi t}{2},&\tau=0.
    \end{cases}
\]
\begin{lem}
Let $\theta\in C([-1,1])\cap C^1((-1,1))$ and $c>0$ be such that
\begin{align*}
    \theta(-1)=-\frac{\pi}{2},\quad
    \theta(1)=\frac{\pi}{2},\quad
    0<2c(1-\tau t)\theta'(t)\leq\pi,
    \quad t\in(-1,1).
\end{align*}
Then \(c\leq c_\tau\). If \(c=c_\tau\), then \(\theta=\theta_\tau\). In particular, $\theta_\tau$ maps $[-1,1]$
bijectively onto $[-\pi/2,\pi/2]$ and satisfies 
$\theta_\tau'(t)=\pi/(2c_\tau(1-\tau t))$ for all $t\in(-1,1)$.
\end{lem}
\begin{proof}
Since $0<\theta'(t)\leq\pi/(2c(1-\tau))$ on $(-1,1)$,
    $\theta$ is Lipschitz on $[-1,1]$ and hence
    \begin{align*}
        \pi=\theta(1)-\theta(-1)
        =\int_{-1}^1\theta'(t)\dd t
        \leq\frac{\pi}{2c}\int_{-1}^1\frac{\dd t}{1-\tau t}
        =\frac{\pi c_\tau}{c},
    \end{align*}
    which gives $c\leq c_\tau$. If $c=c_\tau$, then 
    $\theta'(t)=\pi/(2c_\tau(1-\tau t))$ for every $t\in(-1,1)$.
    Integrating this identity and using $\theta(-1)=-\pi/2$
    gives the asserted formula for $\theta$.
\end{proof}
    
\begin{lem}
There exists a unique continuous odd function
    $\Phi_\tau:\overline{\mathbb D}\to\mathbb C$ such that $\Phi_{\tau}$ is holomorphic on $\mathbb{D}$ and $\Phi_\tau$ satisfies
    \[
        \operatorname{Im}(\Phi_\tau(e^{is}))=\theta_\tau^{-1}(s),
        \qquad -\pi/2\leq s\leq\pi/2.
    \]
    Moreover, $\Phi_\tau$ is a conformal bijection from $\mathbb D$
    onto the bounded origin-symmetric convex domain $D_{\lambda_\tau}$,
     where, for $t\in[-1,1]$,
    \begin{align*}
        \lambda_{\tau}(t)=\frac{1-\tau t}{\pi}\Bigg[(1-\tau)\int_{-1}^1
          \frac{\arctanh(\sin\theta_\tau(s))}{(1-\tau s)^2}\dd s
 -2\int_{-1}^t\frac{\arctanh(\sin\theta_\tau(s))}{(1-\tau s)^2}\dd s\Bigg].
    \end{align*}
\end{lem}

\begin{proof}
    Suppose first that such a function $\Phi_\tau$ exists. Since $\Phi_{\tau}$ is odd,  Lemma \ref{Schwarz formula} \mbox{gives that}
    \begin{align*}
        i\Phi_{\tau}(z)&=\frac{1}{2\pi }\int_{-\frac{\pi}{2}}^{\frac{3\pi}{2}}\frac{e^{is}+z}{e^{is}-z}\text{\rm Re}(i\Phi_{\tau}(e^{is}))\dd s+i\text{\rm Im}(i\Phi_{\tau}(0))
        \\
        &=-\frac{1}{2\pi }\int_{-\frac{\pi}{2}}^{\frac{3\pi}{2}}\frac{e^{is}+z}{e^{is}-z}\text{\rm Im}(\Phi_{\tau}(e^{is}))\dd s
        \\
        &=-\frac{1}{2\pi }\int_{-\frac{\pi}{2}}^{\frac{\pi}{2}}\left(\frac{e^{is}+z}{e^{is}-z}-\frac{e^{is+i\pi}+z}{e^{is+i\pi}-z}\right)\text{\rm Im}(\Phi_{\tau}(e^{is}))\dd s
        \\
        &=-\frac{1}{2\pi }\int_{-\frac{\pi}{2}}^{\frac{\pi}{2}}\left(\frac{e^{is}+z}{e^{is}-z}-\frac{e^{is+i\pi}+z}{e^{is+i\pi}-z}\right)\theta_{\tau}^{-1}(s)\dd s,\quad z\in\mathbb{D}.
    \end{align*}
    Moreover, note that $\frac{e^{is}+z}{e^{is}-z}=\frac{1+ze^{-is}}{1-ze^{-is}}=1+2\sum_{j=1}^{\infty}z^je^{-i(sj)}$, which implies that 
    \begin{align*}
        \Phi_{\tau}(z)
        &=\frac{i}{2\pi}\int_{-\frac{\pi}{2}}^{\frac{\pi}{2}}
        \left(\frac{e^{is}+z}{e^{is}-z}
        -\frac{e^{is+i\pi}+z}{e^{is+i\pi}-z}\right)
        \theta_{\tau}^{-1}(s)\dd s=\frac{8c_{\tau}}{\pi^2}\sum_{j=0}^{\infty}
        \frac{(-1)^jz^{2j+1}}
        {(2j+1)(2j+1-2i\arctanh\tau/\pi)}.
    \end{align*}
    Thus, we have the uniqueness of $\Phi_{\tau}$.
    
      In contrast, define $\Phi_\tau$ by the series above. Its
      coefficients are bounded in absolute value by
    $8c_\tau/(\pi^2(2j+1)^2)$. Thus, it converges absolutely and
    uniformly on $\overline{\mathbb D}$ and defines a continuous odd
    function there that is holomorphic on $\mathbb D$. Moreover, as will be shown in Lemma~\ref{lambda-properties} below, the function $\lambda_\tau$ is strictly concave and satisfies $\lambda_\tau(1)=-\lambda_\tau(-1)$. Thus, by Lemma~\ref{boundary to conformal}, it suffices to prove that
    $\Phi_{\tau}(e^{i\theta_{\tau}(t)})=\lambda_{\tau}(t)+it$
    for $t\in[-1,1]$.
    
    Let $\Phi_{\tau}(e^{i\theta_{\tau}(t)})=x(t)+iy(t),\; t\in [-1,1]$. By differentiating $\Phi_{\tau}$, we have 
\[
z\Phi_\tau'(z)
-\frac{2i\arctanh\tau}{\pi}\Phi_\tau(z)
=\frac{8c_\tau}{\pi^2}\arctan z,
\quad z\in\mathbb D.
\]
Letting $z=re^{is}$ gives
\[
\frac{d}{ds}\Phi_\tau(re^{is})
=-\frac{2\arctanh\tau}{\pi}\Phi_\tau(re^{is})
+\frac{8ic_\tau}{\pi^2}\arctan(re^{is}),\quad r\in (0,1),\; s\in [-\pi/2,\pi/2].
\]
Since $\arctan(z)$ is continuous on $(\overline{\mathbb{D}})\backslash\{i,-i\}$, for any $[a,b]\subset (-\pi/2,\pi/2)$, we have
\begin{align*}
    \Phi_{\tau}(e^{ib})-\Phi_{\tau}(e^{ia})&=\lim_{r\to 1^-}(\Phi_{\tau}(re^{ib})-\Phi_{\tau}(re^{ia}))
\\
&=\lim_{r\to 1^-}\int_{a}^{b}-\frac{2\arctanh\tau}{\pi}\Phi_{\tau}(re^{is})+\frac{8ic_\tau}{\pi^2}\arctan(re^{is})\dd s
\\
&=\int_{a}^{b}-\frac{2\arctanh\tau}{\pi}\Phi_{\tau}(e^{is})+\frac{8ic_\tau}{\pi^2}\arctan(e^{is})\dd s.
\end{align*}
Thus, 
\[
\frac{d}{ds}\Phi_\tau(e^{is})
=-\frac{2\arctanh\tau}{\pi}\Phi_\tau(e^{is})
+\frac{8ic_\tau}{\pi^2}\arctan(e^{is}),\quad  s\in (-\pi/2,\pi/2).
\]
Together with $\theta_{\tau}'(t)=\frac{\pi}{2c_{\tau}(1-\tau t)}$, this implies that 
\begin{align}
    \label{ODE}
    (1-\tau t)x'(t)+\tau x(t)
=-\dfrac2\pi\arctanh(\sin\theta_\tau(t))\quad\text{and}\quad
(1-\tau t)y'(t)+\tau y(t)&=1
\end{align}
for $t\in (-1,1)$. Recall that $\Phi_{\tau}$ is odd, $\theta_{\tau}(1)=\pi/2$ and $\theta_{\tau}(-1)=-\pi/2$. It follows that $x(-1)+x(1)=0$ and $y(-1)+y(1)=0$. Therefore, we have $x(t)=\lambda_\tau(t)$ and $y(t)=t$.
\end{proof} 

To apply the results of Sections~\ref{3} and~\ref{4},
we need the following properties of $\lambda_\tau$.
 \begin{lem}
 \label{lambda-properties}
 The function $\lambda_\tau$ is continuous and strictly concave
    on $[-1,1]$ and satisfies $\lambda_\tau(1)=-\lambda_\tau(-1)$.
    Moreover, let $\widetilde\lambda_\tau(t)
    =\lambda_\tau(t)-\lambda_\tau(1)t$. Then
    \[
        \widetilde{\lambda}_{\tau}(-1)=\widetilde{\lambda}_{\tau}(1)=0,\qquad
        \widetilde\lambda_\tau>0\text{ on }(-1,1),\qquad
        \inf_{t\in(-1,1)}\frac{\widetilde\lambda_\tau(t)}{\sqrt{1-t^2}}=0.
    \]
 \end{lem}
 \begin{proof}
    Equation \eqref{ODE} and $\theta_{\tau}'(t)=\frac{\pi}{2c_{\tau}(1-\tau t)}$ give that 
    \[
\begin{aligned}
(1-\tau t)\lambda_\tau''(t)=-\frac2\pi
\frac{\theta_\tau'(t)}{\cos\theta_\tau(t)}=-\frac1{c_\tau(1-\tau t)\cos(\theta_\tau(t))}<0.
\end{aligned}
\]
Thus, $\lambda_\tau''(t)<0$ for $t\in (-1,1)$ and hence $\lambda_\tau$ is strictly concave. By the definition of $\lambda_\tau$, we have $\lambda_\tau(1)=-\lambda_\tau(-1)$ and hence $\widetilde{\lambda}_{\tau}(-1)=\widetilde{\lambda}_{\tau}(1)=0$. Since $\widetilde{\lambda}_{\tau}$ is strictly concave, we have $\widetilde{\lambda}_{\tau}>0$ on $(-1,1)$. It suffices to prove that $\inf_{t\in(-1,1)}\frac{\widetilde{\lambda}_{\tau}(t)}{\sqrt{1-t^2}}=0$.

Recall that $\theta_{\tau}(1)=\pi/2$ and $\theta_{\tau}'(t)=\frac{\pi}{2c_\tau(1-\tau t)}$. It follows that 
\begin{align*}
    \cos\theta_{\tau}(t)
=\cos\theta_{\tau}(1)
-\sin\theta_{\tau}(1)\theta_{\tau}'(1)(t-1)
+O((1-t)^2)=\frac{\pi(1-t)}{2c_\tau(1-\tau)}+O((1-t)^2).
\end{align*}
Thus, $\lambda_{\tau}''(t)=-\frac{2}{\pi(1-\tau)(1-t)}+O(1)$ and hence $\lambda_{\tau}'(t)=\frac{2}{\pi(1-\tau)}\log(1-t)+O(1)$. Consequently, $\lambda_{\tau}(t)=\lambda_{\tau}(1)-\frac{2}{\pi(1-\tau)}(1-t)\log(1-t)+O(1-t)$, which yields $\inf\limits_{t\in(-1,1)}\frac{\widetilde{\lambda}_{\tau}(t)}{\sqrt{1-t^2}}=0$.
 \end{proof}

Combining the preceding construction with the results
of Sections~\ref{3} and~\ref{4}, we are now in a position
to prove Theorem~\ref{1.1}.
\begin{proof}[Proof of Theorem~\ref{1.1}]
Fix $0\leq\tau<1$ and take $\lambda=\lambda_\tau$ in
Section~\ref{4}. The preceding lemmas show that the corresponding
conformal map is $\Phi=\Phi_\tau$, with boundary parameter
$\theta=\theta_\tau$. Since
$2c_\tau(1-\tau t)\theta_\tau'(t)=\pi$ on $(-1,1)$,
Theorem~\ref{general-lambda-integral} applies with $c=c_\tau$.
Together with $S^K_{\lambda_\tau}(y)\subset K$, it gives
\begin{align*}
 \int_K\int_{K^\circ}
 \frac{\dd x\dd y}{(1-\tau\langle x,y\rangle)^{n+1}}
 \geq\int_{K^\circ}\int_{S^K_{\lambda_\tau}(y)}
 \frac{\dd p\dd y}{(1-\tau\langle p,y\rangle)^{n+1}}\geq\frac{4^n}{n!}c_\tau^n.
\end{align*}

    Suppose that equality holds. Then, by the first inequality above,
    \[
        \int_{K^\circ}\int_{K\setminus S^K_{\lambda_\tau}(y)}
        \frac{\dd p\dd y}{(1-\tau\langle p,y\rangle)^{n+1}}=0.
    \]
    Since the integrand is strictly positive, it follows that
    $|S^K_{\lambda_\tau}(y)|_n=|K|_n$ for almost every
    $y\in K^\circ$. By Lemma \ref{basic lemma equality} (2),
    $S^K_{\lambda_\tau}(y)=S^K_{\widetilde\lambda_\tau}(y)$
    for every $y\in K^\circ$. Since $\widetilde\lambda_\tau$
    satisfies all the assumptions of Theorem \ref{thm:coverage},
    that theorem implies that $K$ is a Hanner polytope.

    Conversely, if $K$ is a Hanner polytope, then the equality
for $0<\tau<1$ follows from \cite[Lemma~3.4]{FVW},
and the case $\tau=0$ follows by continuity.
\end{proof}

\appendix
\section{Auxiliary results on Hanner polytopes}\label{app:hanner}

In this appendix, we establish two auxiliary results on
Hanner polytopes used in the proof of
Theorem~\ref{thm:coverage}.
The first concerns the support sets of two-dimensional
linear images of Hanner polytopes, while the second
provides a characterization in terms of their faces.
\begin{lem}
\label{hanner-images}
Let $P\subset\rn$ be a Hanner polytope and let
    $T:\rn\to\mathbb R^2$ be a linear map. For real numbers
    $a_1<\cdots<a_m$ with $m\geq1$, if the support sets
    $F(TP,(1,a_j))$, $j=1,\ldots,m$, lie in a common open
    half-plane through the origin, then their inverse images
    $P\cap T^{-1}(F(TP,(1,a_j)))$ lie in a common nonempty
    proper face of $P$.
\end{lem}
\begin{proof}
We proceed by induction on $n$. If $n=1$ or $m=1$, the  assertion is  immediate. Now assume that $n>1$ and $m>1$. Since the assertion is invariant under replacing $(P,T)$
by $(Q^{-1}P,T\circ Q)$ for any invertible linear map
$Q:\rn\to\rn$,  we may assume that
$P=P_1\oplus_\infty P_2$ or $P=P_1\oplus_1 P_2$,
where $P_i\subset\mathbb R^{n_i}$ are Hanner polytopes
with $n_1+n_2=n$. Let $T_i$ be the restriction of $T$ to the
    $i$th factor, and write
    \[
        G_j=P\cap T^{-1}(F(TP,(1,a_j))),\enspace
        G_{i,j}=P_i\cap T_i^{-1}(F(T_iP_i,(1,a_j))),
        \enspace i=1,2,\quad j=1,\ldots,m.
    \]

    $\textbf{Case 1.}$ $P=P_1\oplus_\infty P_2$.
    
    Since $TP=T_1P_1+T_2P_2$, we have
    \[
        F(TP,(1,a_j))=F(T_1P_1,(1,a_j))+F(T_2P_2,(1,a_j)),
        \qquad j=1,\ldots,m.
    \]
    By the half-plane assumption,
    $F(TP,(1,a_1))\cap(-F(TP,(1,a_m)))=\emptyset$.
    Consequently,
    \[
        F(T_1P_1,(1,a_1))\cap(-F(T_1P_1,(1,a_m)))=\emptyset
        \quad\text{or}\quad
        F(T_2P_2,(1,a_1))\cap(-F(T_2P_2,(1,a_m)))=\emptyset.
    \]
    Without loss of generality, assume that the first intersection
    is empty. In particular, since $a_1<\cdots<a_m$, this implies that all the support sets $F(T_1P_1,(1,a_j))$ lie
    in a common open half-plane through the origin. By the induction hypothesis, there exists a nonempty proper
    face $F_1$ of $P_1$ containing $G_{1,j}$ for every $j$.
    Since $G_j=G_{1,j}\times G_{2,j}$, all the sets $G_j$ lie
    in the common nonempty proper face $F_1\times P_2$ of $P$.

    $\textbf{Case 2.}$ $P=P_1\oplus_1 P_2$.
    
    Since $TP=\conv(T_1P_1\cup T_2P_2)$, its support function
    satisfies $h_{TP}=\max\{h_{T_1P_1},h_{T_2P_2}\}$.
    For $i=1,2$, let
    \[
        J_i=\{j:h_{TP}(1,a_j)=h_{T_iP_i}(1,a_j)\}.
    \]
    For every $j\in J_i$, we have
    $F(T_iP_i,(1,a_j))\subset F(TP,(1,a_j))$.
    Thus, the support sets $F(T_iP_i,(1,a_j))$, $j\in J_i$,
    lie in the same open half-plane as the original support sets.
    If $J_i\neq\emptyset$, the induction hypothesis gives a
    nonempty proper face $F_i$ of $P_i$ containing $G_{i,j}$
    for every $j\in J_i$. If $J_i=\emptyset$, choose any
    nonempty proper face $F_i$ of $P_i$.

    We claim that $\conv((F_1\times\{0\})\cup(\{0\}\times F_2))$
    is the desired face of $P$. Indeed, let $v\in G_j$ and write
    $v=(\alpha v_1,(1-\alpha)v_2)$, where $v_i\in P_i$ and
    $0\leq\alpha\leq1$. Then
    \begin{align*}
        h_{TP}(1,a_j)
        &=\alpha\langle T_1v_1,(1,a_j)\rangle
        +(1-\alpha)\langle T_2v_2,(1,a_j)\rangle\\
        &\leq\alpha h_{T_1P_1}(1,a_j)
        +(1-\alpha)h_{T_2P_2}(1,a_j)\leq h_{TP}(1,a_j).
    \end{align*}
    If $\alpha>0$, equality implies that $j\in J_1$ and
    $v_1\in G_{1,j}\subset F_1$. Similarly, if $1-\alpha>0$,
    then $j\in J_2$ and $v_2\in G_{2,j}\subset F_2$.
    Therefore, every $G_j$ is contained in
    $\conv((F_1\times\{0\})\cup(\{0\}\times F_2))$.

    Finally, since each proper face of a polytope is a support set (see, e.g., \cite[Corollary~2.4.2]{Schneider}), there exist
    $u_i\in\mathbb R^{n_i}$ such that $F_i=F(P_i,u_i)$ and
    $h_{P_i}(u_i)=1$ for $i=1,2$. By the definition of the
    $\ell_1$-sum,
    \[
        h_P(u_1,u_2)=1\quad\text{and}\quad
        F(P,(u_1,u_2))=\conv((F_1\times\{0\})\cup(\{0\}\times F_2)).
    \]
 This completes the induction.
\end{proof}

We next establish a characterization of Hanner polytopes
in terms of their faces. To this end, we recall the
following Lemma \ref{Hanner chacterzation}, which was established by Hanner \cite[Main Theorem]{Hanner}
and Hansen and Lima \cite[Corollary~7.4]{HL}.
\begin{lem}
\label{Hanner chacterzation}
Let $P\subset\rn$ be an origin-symmetric polytope with nonempty interior. Then $P$ is a Hanner polytope if and only if every pair of disjoint nonempty
proper faces $F_1,F_2$ admits a facet $E$ such that $F_1\subset E$ and $F_2\subset-E$.
\end{lem}

\begin{thm}
\label{face-condition}
Let $P\subset\rn$ be an origin-symmetric $n$-dimensional
polytope. Then $P$ is a Hanner polytope if and only if
$P\cap\lin F=\conv(F\cup(-F))$ for every proper face \mbox{$F$ of $P$.}
\end{thm}
\begin{proof}
$\textbf{Step 1.}$ Proof of the necessity. It was established by Hansen and Lima
\cite[Proposition~3.11]{HL}. For the convenience of the
reader, we include a direct proof.

Suppose that $P$ is a Hanner polytope and let $F$
be a proper face of $P$. Since
$P\cap\lin F\supset\conv(F\cup(-F))$, by Minkowski's theorem (see, e.g., \cite[Corollary 1.4.5]{Schneider}), it suffices to prove that 
\begin{align*}
    \vertices(P\cap\lin F)\subset F\cup(-F).
\end{align*}
Let $v\in\vertices(P\cap\lin F)$ with $v\notin F$,
and let $E$ be the smallest face of $P$ containing $v$.
Then $v\in\relint E$. We claim that $E\cap F=\emptyset$.
Otherwise, choose $x\in E\cap F$. Since $v\in\relint E$
and $v\neq x$, there exists $\varepsilon>0$ such that
\[
    [x,v+\varepsilon(v-x)]\subset E\cap\lin F
    \subset P\cap\lin F,
\]
which contradicts that $v$ is a vertex of $P\cap\lin F$.
Thus, $E\cap F=\emptyset$. By Lemma
\ref{Hanner chacterzation}, there exists a facet $G$ of $P$
such that $E\subset G$ and $F\subset-G$.
It follows by $F\subset-G$ that $v\in G\cap\lin F=-\big((-G)\cap\lin F\big)=-F.$
Therefore, $\vertices(P\cap\lin F)\subset F\cup(-F)$,
which yields that
$P\cap\lin F=\conv(F\cup(-F))$.

$\textbf{Step 2.}$ Proof of  the sufficiency.

Suppose that $P\cap\lin F=\conv(F\cup(-F))$
for every proper face $F$ of $P$. Let $A,B$ be two
disjoint proper faces of $P$, and choose a face
$F\supset A$ maximal among all the faces of $P$
disjoint from $B$. We claim that
\[
    \lin F\cap\relint B\neq\emptyset.
\]
Otherwise,  there exists
$u\in\s$ such that $u\perp\lin F$ and
$\langle u,x\rangle\leq0$ for every $x\in B$.
Since each proper face of a polytope is a support set (see, e.g., \cite[Corollary~2.4.2]{Schneider}), there exists $y\in\rn$
such that $F=F(P,y)$. For $t\geq0$, let $y(t)=y+tu$.
Then
\begin{align*}
    \langle x,y(t)\rangle&=h_P(y),\quad \forall x\in F\quad\text{and}\quad
    h_B(y(t))\leq h_B(y)<h_P(y).
\end{align*}
In particular, since $h_P(y(t))\geq h_P(y)$, we have
$B\cap F(P,y(t))=\emptyset$ for every $t\geq0$.

Now, define
\[
    f(t)=\max\{\langle v,y(t)\rangle:
    v\in\vertices P\setminus\vertices F\}.
\]
Since $F=F(P,y)$, we have $f(0)<h_P(y)$.
Moreover, since $P$ is an origin-symmetric
$n$-dimensional polytope and $u\perp\lin F$,
there exists $v\in\vertices P\setminus\vertices F$
such that $\langle v,u\rangle>0$.
Thus, $f(t)\to+\infty$ as $t\to+\infty$, and hence there exists $t_0>0$
such that $f(t_0)=h_P(y)$.
Together with
$\langle x,y(t_0)\rangle=h_P(y)$ for every $x\in F$,
this implies that $F\subsetneq F(P,y(t_0))$.
Since $B\cap F(P,y(t_0))=\emptyset$, this contradicts
the maximality of $F$. Therefore,
$\lin F\cap\relint B\neq\emptyset$.

Choose $p\in\lin F\cap\relint B$. By assumption,
\[
    p\in P\cap\lin F=\conv(F\cup(-F)).
\]
Since $B$ is a face of $P$ disjoint from $F$,
it follows that $p\in-F$. Thus,
$\relint B\cap(-F)\neq\emptyset$ and hence $B\subset-F$.
Consequently, any facet $G$ of $P$ containing $F$
satisfies
\[
    A\subset F\subset G
    \quad\text{and}\quad
    B\subset-F\subset-G.
\]
By Lemma \ref{Hanner chacterzation}, $P$ is a Hanner
polytope, which completes the proof.
\end{proof}

\vskip 5pt

\noindent\textbf{Declaration of competing interest}: We declare that we have no
conflict of interest.

\noindent\textbf{Data availability}: Not applicable.

\end{document}